\documentclass{article}
\usepackage{amsfonts}
\usepackage{amsmath}
\usepackage{graphicx}
\usepackage[T1]{fontenc}

\begin{document}

\begin{center}
\bigskip

\vspace*{0.2cm} \thispagestyle{empty}

\bigskip

\bigskip

\bigskip

\bigskip

{\huge 100 years of Lotka-Volterra,}

\vspace{0.3cm}

{\huge van der Pol}

\vspace{0.4cm}

{\huge and... Metropolis!}

\bigskip

\bigskip

\bigskip

\bigskip

\bigskip

{\small by}

\vspace{0.1cm}

F. Zinoun

\vspace{0.3cm}

{\small Department of Mathematics}

{\small Faculty of Science of Rabat, Morocco}

{\small f.zinoun@um5r.ac.ma}

\bigskip

\bigskip

\bigskip

\bigskip

\bigskip

\bigskip

\bigskip

\bigskip

\bigskip

\includegraphics[scale=0.75]{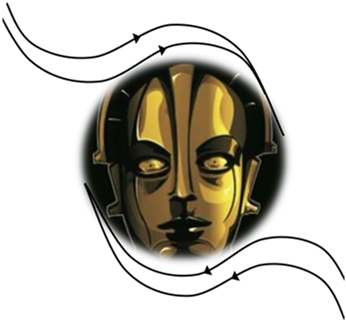}

\newpage
\end{center}

\vspace*{2.5cm}

\begin{flushright}
\textit{\textquotedblleft The mediator between brain and hands must be the
heart.\textquotedblright }

\vspace{0.2cm}

--- \textit{Thea von Harbou}

\textit{Metropolis}

\textit{Berlin, 1926}
\end{flushright}

\textit{\bigskip }

\newpage

\vspace*{2.8cm}

\textit{This is not a celebration of a centenary in the strict calendar
sense of the term, nor is it an attempt to draw any connection -- via
Goodwin's class struggle model -- between the predator-prey model and the
societal structure of von Harbou's futuristic and dystopic city [1].
Furthermore, it would be too fanciful to see in the van der Pol model [2]
the beat of the heart meant to mediate between the brain and the hands of
society (!) Above all, this is certainly not a discussion about the
authorship of the Lotka-Volterra model [3,4], a debate that proves -- for
reasons that will become clear later -- to be pointless, if not entirely
meaningless. Instead, what follows is a fresh and brief immersion into the 
\OE uvre, avoiding as much as possible the simple overview, approached with
a subjectively literary sensibility and, with the permission of the
discerning yet somewhat indulgent reader, drawing some analogies that are --
to say the least -- surreal and delirious!}

\bigskip

\bigskip

\bigskip

\noindent{\small [1] Thea von Harbou, \textit{Metropolis}, Berlin, August
Scherl Verlag, 1926, 273 p.}

\vspace*{0.2cm}

\noindent {\small [2] Balthasar van der Pol, \textit{On \textquotedblleft
Relaxation-Oscillations\textquotedblright }, The London, Edinburgh, and
Dublin Philosophical Magazine and Journal of Science, 2, 978-992, 1926.}

\vspace*{0.2cm}

\noindent{\small [3] Alfred J. Lotka, \textit{Elements of Physical Biology},
Williams \& Wilkins Company, Baltimore 1925.}

\vspace*{0.2cm}

\noindent {\small [4] Vito Volterra, \textit{Variazionie fluttuazioni del
numero d'individui in specie animali conviventi}, Memorie della Reale
Accademia Nazionale dei Lincei, Classe di Scienze Fisiche, Matematiche e
Naturali, Serie 6 II (3), S. A. Tipografica Leonardo da Vinci, Citt\`{a} di
Castello, 85 pp., 1926.}

{\small \bigskip }

\bigskip \newpage

\ \ \vspace*{2.8cm}

\ \ \ \textit{On the menu ..}

\bigskip \bigskip

1. Prologue: Lotka litterateur, Volterra legislator!

\bigskip

2. On definition in Lotka's \OE uvre

\bigskip

3. The qualitative aspect at Lotka and Volterra's

\bigskip

4. Predator and prey as they appear in official registers

\bigskip

5. Predator and prey in Paradise \textit{(The lion's tale)}

\bigskip

6. On validity of the Lotka-Volterra model:

\ \ \ \ Gause, following van der Pol's footsteps

\bigskip

7. On cyclicity of life: \textit{In Bed}, by Rare Earth (Get Ready, $1969)$

\bigskip

8. Lotka's herbivore and Volterra's carnivore models

\bigskip

9. Epilogue: Let's go (re)see Metropolis, the film!

\bigskip

\newpage

\section{Prologue:\newline
Lotka litterateur, Volterra legislator!}

\noindent \textit{\guillemotleft\ Voil\`{a} un homme qui a fait de son mieux
pour ennuyer deux ou trois cents de ses concitoyens{\tiny \ }; mais son
intention \'{e}tait bonne, et il n'y a pas l\`{a} de quoi d\'{e}truire Pers%
\'{e}polis. \guillemotright }

\bigskip

\noindent It is with this quotation from Voltaire, spoken by his character
the Scythian Babouc in \textit{The World As It Goes}, that Alfred Lotka
graces the title page of his \textit{Elements of Physical Biology}. We know
that Babouc had just attended a gathering in one of the most superb temples
of Persepolis, where a magi \textit{talked a long time of vice and virtue,
divided into several parts what needed no division at all, proved
methodically what was sufficiently clear, and taught what everybody knew}.
He then said: \textit{this man had done his best to tire two or three
hundred of his fellow-citizens; but his intention was good, and there is
nothing in this that should occasion the destruction of Persepolis}. So, a
touch of self-deprecation, and one immediately recognizes -- and this
impression will grows as one delves deeper into the treatise -- Lotka's
literary talent, the scholar-writer who marries scientific rigor to the
beauty of expression. This literary quality, a desirable trait in any man of
science, was, incidentally, the subject of a recent column by our colleague
Fouad Laroui, who invoked Ibn `Arab\={\i}'s concept of the \textit{Perfect
Man }-- a reflection that caused quite a stir within the Academy of the
Kingdom\ldots

\vspace*{0.2cm}

\noindent Right from the start, following a dedication to the memory of his
Professor, John Henry Poynting, Lotka engages in an almost philosophical
discussion regarding the very point of writing a preface. He defines a
preface as \textit{that part of a book which is written last, placed first,
and read least} (!) In an attempt to justify it, he finds himself writing a
preface to The preface, and is admirably ensnared by Josiah Royce's paradox
concerning an infinite sequence of maps, each containing within itself its
own replica on a reduced scale. In modern terminology, one might rather
refer today to the self-similarity of a fractal...

\vspace*{0.2cm}

\noindent As for Vito Volterra, he proves pragmatic from the outset -- at
least in the work under discussion here. He received a clear request from
his (future) son-in-law, the naturalist Umberto D'Ancona, regarding \textit{%
statistics [the latter] was making in fishery in the period during the war
and in periods before and after, asking [him] if it were possible to give a
mathematical explanation of the results which he was getting in the
percentages of the various species in these different periods}. The eminent
mathematician immediately got to the heart of the matter, soon announcing
that he had formulated and solved the problem -- thereby establishing his
famous laws, which the devout reader might well take for the Ten
Commandments of population dynamics!

\bigskip

\noindent Volterra might well have responded to D'Ancona ironically -- much
as the great poet and philosopher Ab\={u} l-`Ala' al-Ma`arr\={\i} did in his
reply to the theologian Ibn al-Q\={a}rih', with his thousand-year-old Divine
Comedy, \textit{The Epistle of Forgiveness}. Before proposing his model and
deriving its governing laws, he could have cast his colleague as a tiny
biological creature, forcing him to experience the daily horror of the
struggle for life in the depths of the sea. To the point of leading him to
question the beauty perceived by the first Schopenhauerian eye, the
predation as a necessary engine for evolution, and Man as \textit{the
crowning achievement} of that very evolutionary process, following Father
Teilhard de Chardin. But in fact, upon receiving this request from his
\textquotedblleft son-in-love\textquotedblright\ -- and setting aside any
psychoanalysis of \textquotedblleft family dynamics\textquotedblright\ -- it
seems that Volterra, given the orthodox way in which he approached the
problem, was not driven solely by the desire to explain the population
fluctuations of marine species in the Adriatic, but also by the wish to
demonstrate his own mathematical talent to his \textquotedblleft
relative\textquotedblright . He constructs the model, performs the analysis,
establishes the fundamental laws, and confirms the results. The matter is
closed.

\section{On definition in Lotka's \OE uvre}

\noindent\textit{\guillemotleft\ Truth comes out of error more readily than
out of confusion. \guillemotright }

\vspace*{0.2cm}

\noindent It is with this quotation from Francis Bacon that Lotka begins his
first chapter, which deals with definitions -- and, indeed, with the
definition of a definition: \textit{A definition is a purely arbitrary thing}%
. He then proceeds to discuss the notion of expediency in the choice of
terminology, concluding with this great line about the very definition of
life, borrowed from Sir William Bayliss :

\vspace*{0.2cm}

\noindent \textit{If asked to define life I should be inclined to do as
Poinsot, the mathematician did, as related by Claude Bernard:
\textquotedblleft If anyone asked me to define time, I should reply: Do you
know what it is that you speak of? If he said Yes, I should say, Very well,
let us talk about it. If he said No, I should say, Very well, let us talk
about something else.\textquotedblright }

\vspace*{0.2cm}

\noindent The fastidious reader, however, might find it somewhat surprising
that, while the author grants considerable weight to concepts such as
evolution, irreversibility, or equilibrium -- even subjecting them to a
quasi-philosophical analysis -- he shows far less interest in the
(mathematical definition of the) concept of stability, a notion that is
nonetheless central and intimately linked to that of equilibrium. No
reference made to the Thesis of Aleksandr Lyapunov, which was translated
into French and circulated throughout the Western world as early as $1907,$
and which remains the definitive authority on the modern theory of the
stability of motion. The reference to \'{E}mile Picard's late-$19$th-century
treatise on analysis in this context is unconvincing; the eminent
mathematician should be better remembered -- among other major contributions
-- for his celebrated method of successive approximations, applied once the
existential anxieties surrounding solutions have been laid to rest on the
couch of the Cauchy-Lipschitz theorem. Yet, although the question of the
stability of equilibria is addressed in a stark, dichotomous fashion \textit{%
(some stable, some unstable)}, it becomes clear -- from the moment the term
is first introduced on page $59$ and throughout the remainder of the text --
that the author is, in fact, referring to asymptotic stability, as seen, for
instance, in this passage on page $61$: \textit{In this case, obviously,
equilibrium is stable, since, by allowing sufficient time to elapse, we can
always make the system approach as near as we please to }$X_{i}=C_{i}$%
\textit{\ [the equilibrium], for all values of the subscript }$i\mathit{.}$%
\textit{\ }Or, a little further on, on page $111$:\textit{\ More than this,
it is also stable in the sense that, if disturbed by a temporary change in
the conditions of life (e.g., war), it will spontaneously return upon
restoration of normal conditions}. The author also alludes to orbital
stability and employs his ridgeline metaphor to evoke instability, all while
attempting to physically unravel the mysteries of consciousness. It should
be noted, however -- and this is highly significant -- that although a clear
mathematical definition of stability (along with its various nuances) is
lacking, Lotka does make use, albeit somewhat vaguely, of the concept of
metastability of an equilibrium -- specifically when that equilibrium
corresponds to a \textit{relative} minimum of the thermodynamic potential.
Better yet, his analysis of stability on pages $158$-$159$ is curiously
reminiscent of Lyapunov's second method. In a sense, he is rather like
Monsieur Jourdain who\ldots

\vspace*{0.2cm}

\noindent Volterra, for his part, is careful to specify that the concept of
stability is understood in a sense analogous to that of the stability of
equilibria in mechanics: \textit{The deviations from the stationary state
can be made as small as we please, provided the initial state is
sufficiently near to the stationary state}. That says it all -- all that's
missing are the neighborhood\ and the sub-neighborhood!

\vspace*{0.2cm}

\noindent Finally, it should be noted that Lotka also finds occasion to
praise instability (in the evolutionary sense of the term) when, in
concluding his chapter on the displacement of equilibrium, he states:

\vspace*{0.2cm}

\noindent\textit{Indeed, we, of the human race, have good reason to be
mindful of this fact, for the wholly unparalleled rapidity of our scientific
and industrial evolution in past decades is itself the most brilliant
example of instability and its cumulative power as a factor in evolution}.

\vspace*{0.2cm}

\noindent In fact, this chapter dealt with \textit{benign cumulative cycles}%
, admirably exemplified by the evolutionary interaction between thought and
language, fundamental and applied sciences, eye and hand. Regarding this
last example, he notes in the Addenda on page $439$:

\vspace*{0.2cm}

\noindent\textit{The role of the hands in the evolution of man's
intelligence seems to have been clearly recognized by the Greek philosopher
Anaxagoras (500-428 B.C.) \textquotedblleft He explained man's intelligence
by the power of manipulation that came when the forelimbs were freed from
the tasks of locomotion\textquotedblright\ (W. Durant)}.

\vspace*{0.2cm}

\noindent \textquotedblleft The forelimbs were freed from the tasks of
locomotion.\textquotedblright\ How could one fail to recognize here the
famous \textquotedblleft He learned how to walk on two legs, and his hands
were free\textquotedblright\ from Nobel laureate Naguib Mahfouz's \textit{%
Adrift on the Nile}, brought to the screen by the talented Hussein Kamal in
1971? And how could one resist drawing a parallel -- or perhaps a
counter-parallel -- between von Harbou's underworld, bitterly forced upon
the metropolitan working class, and the depths into which the
post-revolutionary Egyptian intelligentsia has so delectably chosen to sink?

\section{The qualitative aspect at Lotka and Volterra's}

\noindent This title is somewhat misleading. In fact, contrary to what it
might suggest, it is quite striking to note that -- aside from a rudimentary
reflex to linearize around an equilibrium point -- the qualitative theory of
differential equations is almost entirely absent from the \OE uvre\footnote{%
\textit{By \OE uvre, we mean the original and century-old treatises that
served as the basis for drafting this note, the author making no claim to an
exhaustive account of the entire body of work by Lotka and Volterra.}} of
both Lotka and Volterra, even though all the fundamental laws developed by
the latter are qualitative in nature. One might even wonder whether the \OE %
uvre of Henri Poincar\'{e} -- a true revolution in the field -- had any
resonance at all for either the author across the Atlantic or the one across
the Alps. While Poincar\'{e}'s name does appear in Lotka's work (on pages $%
28,$ $30,$ $92,$ and $424)$ -- and does not appear anywhere in Volterra's
work -- this does not seem to indicate any genuine familiarity with the
contributions of the man who is, in many respects, considered as the
founding father of the qualitative theory of differential equations.
Consider, for instance, the concept of a Center -- a non-hyperbolic case,
which lies at the heart of what is known today as the Lotka-Volterra model.
In $1885,$ Poincar\'{e} devoted the entire eleventh chapter of the third
installment of his \textit{M\'{e}moire sur les courbes d\'{e}finies par une 
\'{e}quation diff\'{e}rentielle} to this very subject -- a treatment that
the analyses of Lotka and Volterra appear to overlook completely.
Admittedly, the authors had no need to invoke the full mathematical and
qualitative machinery developed by Poincar\'{e} to demonstrate the cyclical
behavior of the trajectories, given that the same result could be reached
through a relatively elementary, textbook-style line of reasoning. But then
again, this was only the Lotka-Volterra model (!); and what if it had been,
for example\ldots

\bigskip

\noindent One might also find it almost trivial how the authors touch upon,
for instance, the non-intersection of trajectories, without any mention of
the Cauchy-Lipschitz theorem, the roots of which actually trace back to
Leonhard Euler. More generally, it appears that none of the major theorems
from the qualitative theory of differential equations -- such as Poincar\'{e}%
-Bendixson's (which is particularly relevant to the van der Pol model, see
below), Hartman-Grobman's (referring here to the analytical version by
Poincar\'{e} from $1879,$ rather than the topological version from the late $%
1950$s$),$ or Dulac's (more accurately, Dulac-\'{E}calle-Ilyashenko,
following the discovery of the well-known error -- a result closely linked
to Hilbert's $16$th problem) -- were deemed worthy of contributing to the
work of Lotka and Volterra. Furthermore, it would be retrospectively
fruitful to apply this entire analytical arsenal to a rigorous verification
of the suggestions put forward by Lotka and Volterra -- particularly
Volterra's fundamental laws, which are stated in a generalized form --
though one might venture to say, if one may be permitted, with perhaps a bit
too much confidence.

\vspace*{0.2cm}

\noindent It should be noted, however, that Volterra -- whose mathematical
reasoning is rigorous yet entirely self-contained, carrying the risk of
arriving at a mathematical result already known -- intuitively employs the
term \textit{center} (or cycles) of fluctuations to describe the equilibrium
of coexistence (or the trajectories surrounding it). Yet, he shows no sign
of an instinctive grasp of, or familiarity with, the qualitative theory of
the time, as can be seen, for instance, in the first paragraph of the third
part concerning conservative and dissipative biological interactions, where
the first statement is simply a consequence of a Lyapunov-Poincar\'{e}
linearization. As for Lotka, while he does reference the work of Adolf
Hurwitz -- at times employing reasoning that borders on what is known today
as the Routh-Hurwitz criterion (see the footnote on page $61)$ -- he
nonetheless reveals a lack of engagement with qualitative theory when he
asserts, on page $62,$ that the linear part of the system -- and that alone
-- determines the fate of trajectories in the vicinity of an equilibrium
point: \textit{A point that here deserves particular emphasis is that, in
order to make these distinctions and indications, it is by no means
necessary to have a complete knowledge, or even very extensive information
regarding the functions }$F$\textit{\ [the vector field]. Only the
coefficients of the first (linear) terms in the Taylor expansion of these
functions enters into the [Jacobian] determinant }$D(\lambda ),$\textit{\
and only these need therefore be known to draw the requisite conclusions
regarding the stability and mode of approach of equilibrium.} This is
further confirmed on page $79,$ unless one restricts the scope to polynomial
vector fields (or, in modern terms, to vector fields of at least class $%
C^{2} $, by virtue of a Hartman theorem of $1960),$ where any oscillatory
behavior is ruled out whenever the Jacobian matrix possesses two real
eigenvalues {}{}of the same sign\ldots

\bigskip

\noindent Finally, it is worth noting -- perhaps somewhat surprisingly --
that among the three scientists whose work we are interested in here, the
one with whom the reader might sense a certain affinity -- if not outright
familiarity -- with qualitative (or, more precisely, geometric) methods is
Balthasar van der Pol, the engineer at the Philips' Glowlampworks Physical
Laboratory. While it is true that, in his analysis of his mathematical
model, van der Pol did not go so far as to construct a Poincar\'{e}%
-Bendixson box to demonstrate the existence of the famous limit cycle, his
use of isoclines to map out the phase portrait is truly remarkable. Looking
at figure $2$ on page $984$ of the magazine in question, one cannot help but
admire the author's professionalism and his aesthetic sensibility. In truth,
this portrait stands up perfectly well against the most sophisticated -- yet
soulless -- plots that one might generate using a computer today!

\begin{center}
\includegraphics[scale=1]{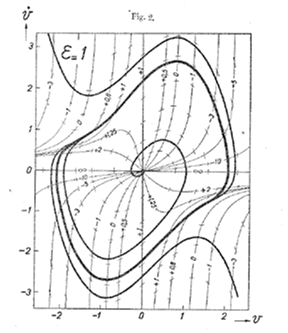}
\end{center}


\begin{center}
{\small Plot of the phase portrait for the van der Pol model [2, p. 984];
the slight tilt to the right originates from the scan of the document
available online.}
\end{center}

\section{Predator and prey as they appear in official registers}

\noindent While the term \textquotedblleft predator-prey
model\textquotedblright\ (which is commutative -- one can also say
\textquotedblleft prey-predator\textquotedblright ) has become almost a
linguistic reflex for anyone working in population dynamics, it is perhaps
curious that neither the word \textquotedblleft predator\textquotedblright\
nor \textquotedblleft prey\textquotedblright\ appears in the writings of
Lotka and Volterra. In such biological associations (to use the terminology
of the era), the labels vary considerably; for the predator, they range from
the most rudimentary -- such as \textit{the species that eats (or feeds
upon) the other} (it really is that simple!) -- to terms like \textit{episite%
} or \textit{saprophyte}, depending on the specific nature of the
interdependence between the species. Besides, one might find it somewhat
amusing that Georgi\u{\i} Gause -- of the Zoological Institute and the
Biophysics Committee at Moscow University\footnote{%
G. F. Gause, \textit{V\'{e}rifications exp\'{e}rimentales de la th\'{e}orie
math\'{e}matique de la lutte pour la vie}, Expos\'{e}s de Biom\'{e}trie et
de Statistique Biologique IX, Actualit\'{e}s Scientifiques et Industrielles
277, Hermann \& Cie, Paris 1935.}, referred to predators and prey as
aggressors and victims, {}{}respectively, which may introduce a hint of bias
for the reader who has perhaps no intention of making value judgments
regarding the natural interactions between species:

\vspace*{0.2cm}

\noindent \textit{The Cheylete is a true tiger among the peaceful herds of
Mites that graze nearby, and its swift and purposeful movements stand in
stark contrast to the aimless scurrying or sluggish crawling of its victims.
It can move backward -- with ease and great speed -- whenever it deems a
sudden retreat prudent or when for example a smaller individual encounters a
larger member of its own species. Although it lacks eyes, it appears keenly
aware of events in its immediate surroundings, a capability likely due to
the numerous tactile hairs and sensory rods that stud its legs. When
feeding, the Cheylete seizes any part of its victim between its curved
pedipalps, which then snap shut -- much like the blades of a pair of forceps
-- ensuring a grip from which there is no escape.}

\vspace*{0.2cm}

\noindent Admittedly, we humans\textit{\ -- }when faced with a scene of
predation, such as a cheetah hunting a gazelle\textit{\ -- \ }tend to side
with the prey out of empathy, and we may even feel deeply shocked if the
prey happens to be a young animal that has only just opened its eyes to the
world; yet, when we realize that the predators also have offspring to feed%
\textit{\ -- }a responsibility that, incidentally, falls far more heavily
upon the females than the males\textit{\ -- }we find ourselves caught in a
paradox. Better yet, let it be said, while many of us may experience
conflicting impulses when faced with a good meat dish\textit{\ -- }torn
between our taste for meat and our love for animals\textit{\ -- }very few of
us feel any guilt after swatting a mosquito, nor do we give a second thought
to the number of small insects we might have trampled while out for a jog in
the nearby park! \textquotedblleft Insectslaughter\textquotedblright\ or
not, gazelle or mosquito, it becomes clear that this is purely a matter of
scale; the tiny insect can transform into a monstrous and truly formidable
predator, as was the case for the diminutive Mr. Carey (Grant Williams)%
\textit{\ -- }with whom we all inevitably sympathized\textit{\ -- }during
his gladiatorial battle against a spider (!) in Jack Arnold's deeply
philosophical \textit{The Incredible Shrinking Man} (1957). Let us posit,
then, that every living being is, by its very nature, a predator\textit{\ -- 
}if only in its consumption of oxygen or sunlight. And, since the notion of
pleasure and pain cannot be divorced from the concept of consciousness%
\textit{\ -- }or, at the very least, sentience\textit{\ -- }let us
supplement this with a passage from Lotka, in which he goes so far as to
call into question the presumed unconsciousness of inert objects: \textit{%
The inference that [at least a certain form of] consciousness is absent in
non-living matter reminds one somewhat of the assumption commonly made by
ignorant persons that insects or similar voiceless creatures feel no pain}
(...) \textit{The truth is, all we can state with any degree of confidence
is that, if non-living matter possesses any kind of consciousness, this must
be of a character so radically different from our own as wholly to transcend
our powers of imagination}. Let us also add, to bring this paragraph to an
empathetic close, a well-known (though difficult to translate) verse by
al-Ma`arr\={\i}\textit{\ -- }a vegetarian and antispeciesist far ahead of
his time\textit{\ -- }who went so far as to exalt the hand that
compassionately sets a flea free, placing it above the charitable hand!

\section{Predator and prey in Paradise\newline
\textit{(The lion's tale)}}

\noindent \textit{In Paradise, Ibn al-Q\={a}rih' encounters a lion devouring
an entire herd of cattle, including their young -- unappeased even after
consuming a hundred or two hundred head. He then said to himself,
\textquotedblleft the lion, as we knew it, would go without food for several
days after devouring a mere skinny ewe.\textquotedblright\ The lion, sensing
Ibn al-Q\={a}rih's thoughts, is moved to speak: \textquotedblleft O creature
of God! In Paradise, are you not served the sumptuous feast -- a meal that
lasts as long as the Heavens and Earth -- which you may enjoy to your
heart's content without ever reaching satiety, and which never comes to an
end? It is the same for me, I devour whatever I wish by the grace of God;
neither claw nor fang causes any harm to the prey [literal translation, 
\texttt{far\={\i}ssa}' in Arabic] -- which, by the benevolence of God
Almighty, experiences the very same pleasure that I do!\textquotedblright\
The lion then recounts his story involving `Utba Ibn Ab\={\i} Lah'ab, which
took place while the latter was en route to Egypt -- an act that ultimately
earned the lion his place in Paradise\ldots }

\section{On validity of the Lotka-Volterra model:\newline
Gause, following van der Pol's footsteps}

\noindent It would appear that if there is one of the very first works (if
not the first) worthy of serious attention regarding the validity of the
Lotka-Volterra model\textit{\ -- }and the conclusions derived from it\textit{%
\ -- }it is the aforementioned work by Georgii Gause. As the author points
out in his preface, \textit{experimental data that could serve as a
foundation for understanding the processes involved in the struggle for life
are almost entirely lacking}. Concerning the \textit{in situ} observations
upon which Lotka and Volterra relied, he adds: \textit{Regardless of how
brilliant the inspiration behind them may be, considering such data can only
lead to conjectures. The solution to a problem that is so fundamentally
dynamic must be grounded in experimental evidence}. Before arriving at the%
\textit{\ -- }to say the least\textit{\ -- }surprising conclusion that
emerges from Gause's in vitro experiments, it is worth noting a nuance in
his preface that reveals a distinctly qualitative instinct on the part of
the biologist: \textit{If we recall that, due to the complexity of these
equations, mathematicians can -- for the most part -- only identify
qualitative properties, then we, too, shall for the moment demand nothing
more from biological experiments. We wish only to emphasize that our primary
objective will be to establish, in every case, the type [in italics in
text]of changes occurring within a given association -- through qualitative
[in italics] experimentation -- and only subsequently to link this type to
the various subtle quantitative dependencies present within that association}%
. One cannot help but recognize here the spirit of Henri Poincar\'{e}, whose
the author does not hesitate to employ one of the primary techniques\textit{%
\ -- }linearization in the vicinity of an equilibrium\textit{\ -- }to
derive, from the very first pages, qualitative results regarding the
extinction of populations within an association of \textit{two species
belonging to the same \textquotedblleft niche\textquotedblright\ and
competing for the same food source}. Furthermore, much like van der Pol, the
author excels in the use of the method of isoclines, readily identifying
certain intersections as nodes. All of this is presented (translated?) in
impeccable French\textit{\ -- }with the sole exception of the curious
\textquotedblleft point singuli\`{e}re\textquotedblright , which appears
frequently throughout the illustrations\ldots

\vspace*{0.2cm}

\noindent To ensure that this paragraph (and this note in general) does not
turn into a survey of Gause's work (and into a survey, tout court), which is
certainly not the intention, we shall limit ourselves to presenting its main
conclusion, thereby inviting the reader to (re)discover this body of
mathematical-experimental work, which stands firmly in the tradition of the
foundational treatises of Lotka and Volterra. First, however, let us note a
rather surprising fact: Gause's work cannot be separated from that of van
der Pol\textit{\ -- }a connection evident as early as the first chapter,
which addresses the aforementioned competitive model: \textit{We would like
to point out an interesting analogy here. The system of equations (1) [the
competitive model] not only describes the expulsion of one species by
another from the biological association, but it also appears across a wide
range of natural sciences. It serves as the differential equation for the
interaction between two competing processes. As van der Pol (1934) writes:
\textquotedblleft Indeed, it has been shown that one electrical oscillation
suppresses another. It is interesting to note that our equations for this
process\ -- first derived in 1921\ -- are identical to those found in the
now-famous problem in biocenology (Lotka, Volterra). From a mathematical
standpoint, the expulsion of one species by another is analogous to the
problem we examined, in which one oscillation, as it develops, suppresses
the other. However, we shall not pursue this analogy any further
here.\textquotedblright }

\bigskip

\noindent Furthermore, the transition from regular periodic fluctuations%
\textit{\ -- }as in Lotka-Volterra model\textit{\ -- }to relaxation
oscillations\textit{\ -- }as those described by van der Pol\textit{\ -- }is
highlighted at the very beginning of the third chapter, which examines two
species, one of which preys upon the other: \textit{Experimental data
gathered in recent times indicate that the premises underlying equation (1)
[the Lotka-Volterra model] hold true only for very primitive biological
systems. As evolution progresses, organisms develop a range of biological
adaptations that fundamentally alter the nature of the periodic fluctuations
within a mixed population}. Thus, by adopting the deductive method employed
by physicists, the central problem of Gause's work can be framed as follows: 
\textit{How do the biological adaptations that emerge through the process of
evolution influence the qualitative properties [in italics] of biological
fluctuations?} The answer is contained within a small glass vial, barely 1
cm in diameter and 2.5 cm high, where mites struggle for life amidst 0.2 g
of flour! It is, in effect, Yellowstone National Park scaled down to a
microscopic level, with Cheyletus eruditus playing the role of the lynx, and
Aleuroglyphus agilis that of the snowshoe hare! Hence the verdict:

\vspace*{0.2cm}

\noindent \textit{The continuous, classic population fluctuations posited by
Lotka-Volterra can be observed in very primitive biological associations,
where the intensity of attacks by aggressors upon their victims is low and
governed by the laws of chance. As a biological system evolves, various
adaptations emerge that increase the intensity with which aggressors attack
their victims. Ultimately, these classic fluctuations persist only in the
region near the origin of the coordinate system, where the intensity of
attacks is diminished. Beyond this, they disappear; the aggressor may either
fail to become established or, if it does, it may completely wipe out the
victims\ -- thereby leading to its own extinction. In this way, an entirely
new type of fluctuation arises within biological associations\ -- what
physicists term relaxation oscillations (...)}

\bigskip

\noindent\textit{As van der Pol (1934) notes, a characteristic feature of
relaxation oscillations is that, for the greater part of the period, the
phenomenon exhibits a typically aperiodic or asymptotic behavior (a pure
population of victims); subsequently, the system suddenly becomes unstable
(as aggressors or a bacterial infection may gain a foothold), the state
shifts discontinuously to another value, and the discharge process repeats
itself\ -- and so on. Thus, a relaxation oscillation takes the form of a
recurring discharge phenomenon. The time period is determined by a
relaxation time, which is how the phenomenon acquired its name}.

\bigskip

\noindent And to conclude:

\noindent\textit{Such, therefore, is the picture of how biological
associations evolve: the increasing adaptability of aggressors tends to
transform the associations into relaxation associations, while a
corresponding increase in the adaptability of the victims tends to shift
them back toward associations with classic fluctuations.}

\vspace*{0.2cm}

\noindent The Lotka-Volterra model could thus be seen as a kind of
\textquotedblleft antipode\textquotedblright\ to the van der Pol model, with
the actual model of the struggle for life -- which is far more complex --
representing an evolution that \textquotedblleft
oscillates\textquotedblright\ indefinitely between these two configurations.
Interesting!

\section{On cyclicity of life:\newline
\textit{In Bed}, by Rare Earth (Get Ready, $1969)$}

\noindent {\small Tom Baird, Wesley \& Lynn Henderson, based on the quatrain 
\textit{\`{A} son lit} by Isaac de Benserade, translated into English by
Samuel Johnson. Lead vocalist: Pete Rivera. Backing musicians: Rod Richards
(guitar), Kenny James (Hammond B-3 organ / electric piano), John Persh
(bass), Gil Bridges (saxophone / flute).}

\bigskip

\textit{In bed we laugh, in bed we cry}

\textit{And born in bed, in bed we'll die}

\textit{As life goes on and time goes by}

\textit{We're born in bed, in bed we'll die}

\bigskip

\textit{Woman becomes the tree of life}

\textit{A cycle once more to begin}

\textit{Through wisdom gained in ages past}

\textit{She is the start and the end}

\textit{(\ldots )}

\bigskip

\textit{In innocence a child is born}

\textit{A being with no past}

\textit{Yet in his eyes a fear takes shape}

\textit{A fear a fear will last}

\textit{(\ldots )}

\bigskip

\textit{Can fear of death be fear of life?}

\textit{A fear of living life alone}

\textit{When love is found the fear is past}

\textit{And her life becomes known}

\textit{(\ldots )}

\section{Lotka's herbivore and Volterra's carnivore \newline
models}

\noindent Let us return to the facts. What is known today as the
Lotka-Volterra model appears in Lotka's \OE uvre -- specifically on page $88$
-- with the caveat that the coefficients associated with the non-linear
terms are, in principle, functions of the sizes of the two populations. This
occurs in Chapter VIII, which addresses the fundamental equations of
kynetics, dealing with the special cases of two and three dependent
variables. Within the basic framework where one species $S_{1}$ serves as
food for another species $S_{2},$ the author identifies four types of
interdependence:

\vspace*{0.2cm}

\noindent a) \ The organism $S_{2}$ kills $S_{1}$ outright in the process of
predation. The author, however, uses the term \textquotedblleft
episite\textquotedblright\ (etymologically derived from the Greek epi (upon)
and sitos (food)) rather than \textquotedblleft predator.\textquotedblright

\vspace*{0.2cm}

\noindent b) \ $S_{2}$ lives on $S_{1}$ without killing it outright, being
parasitic upon $S_{1}.$ The autor notes that \textit{the host is in most
cases more or less injured by the parasite, and all pathogenic organisms
fall into this class. For this reason, quantitative epidemiology appears as
one of the special branches of the general subject under consideration here.}

\vspace*{0.2cm}

\noindent c) \ $S_{2}$ is \textit{saprophagous} or \textit{saprophytic},
feeding upon the cadavers of $S_{1}$ after death from other causes; or, $%
S_{2}$ may live on waste products discharged by $S_{1}.$ \textit{In contrast
to episites and parasites, saprophagous species are presumably beneficial
rather than injurious to the host species, since they function as
scavengers. }In a way, they are nature's garbage collectors!

\vspace*{0.2cm}

\noindent d) \ $S_{1}$ and $S_{2}$ live in partnership which, as a rule, is
in some degree mutually beneficial. The author provides an obvious example:
Man and his domesticated animals and plants. One might be tempted to add
al-Ma`arr\={\i}'s paradisiacal model, in which the prey willingly offers
itself to the predator -- experiencing the same pleasure as the predator
while being devoured -- in contrast to the domesticated animal (or plant, if
one assumes it possesses some form of consciousness), whose slaughter
(predation of type (a)) is merely delayed, yet meticulously planned, \textit{%
\textquotedblleft \`{a} l'insu de [son] plein gr\'{e}!\textquotedblright }

\bigskip

\noindent The author then engages in a qualitative discussion regarding the
possibility of an oscillatory mode as the one approaches equilibrium, based
on the eigenvalues {}{}of the linearization in the vicinity of that
equilibrium. While not a formal evaluation in the strict sense, the
reasoning is sound -- with the exception of the brief passage mentioned
earlier, which entirely rules out an oscillatory mode in the case of two
real eigenvalues (In fact, it is known that a strictly $C^{1}$ non-linear
perturbation of a node can easily transform it into a focus; curiously,
however, the reverse is never possible.) Unless, perhaps, the inclusion of
an ellipsis following the linear part is intended to imply that the vector
field is of class $C^{\infty }...$

\vspace*{0.2cm}

\noindent The author then proceeds with a concrete example, relating to
interaction of type (b): the epidemiological model developed by Erich
Martini $(1921)$ for malaria control\footnote{%
E. Martini,\textit{\ Berechnungen und Beobachtungen zur Epidemiologie und Bek%
\"{a}mpfung der Malaria auf Grund von Balkanerfahrungen}, Hamburg (Gente)
1921.}. Mathematically, Martini's model is of the Lotka-Volterra type, with
the distinction that the linear component is lower triangular rather than
diagonal. An analysis of the stability of the two equilibria -- based on the
arrangement of the eigenvalues, a study previously conducted by Lotka in $%
1923$ -- is revisited\footnote{%
A. J. Lotka, \textit{Contribution to the analysis of malaria epidemiology},
The American Journal of Hygiene, 3: 1--121, 1923.}, with particular emphasis
on the possibility of an oscillatory approach to equilibrium, which
signifies the potential occurrence of a series of epidemic waves. Notably, a
complete solution to the model was provided by the British mathematician
George Neville Watson\footnote{%
G. N. Watson,\textit{\ Martini's Equations for the Epidemiology of
Immunising Diseases}, Nature, vol. 111, 1923, p. 808.} (not to be confused
with Henry William Watson, whose name is linked to epidemiological models
through the Bienaym\'{e}-Galton-Watson process), in the specific case where
the rate at which individuals leave the infected category -- whether through
recovery or death -- is identical to the fraction of \textquotedblleft
unavailable\textquotedblright\ population that loses immunity or dies per
unit of time. A second example is presented, again within the context of
malaria prevention: the model of Sir Ronald Ross\footnote{%
R. Ross, \textit{The Prevention of Malaria}, Second Edition, 1911, p. 679.},
a Nobel laureate in medicine whose pioneering work laid the foundation for
the now century-old Kermack-McKendrick theory. While mathematically similar
to Martini's model -- dating back to $1911$ and also extensively analyzed by
Lotka in $1923$ -- the author focuses here on highlighting and discussing
the characteristic $S$-shaped curve associated with the spread of a
parasitic epidemic throughout a population.

\vspace*{0.2cm}

\noindent The third example is crucial. It refers to the work of the
Canadian entomologist William Robin Thompson, published in $1922$ in the
Comptes Rendus de l'Acad\'{e}mie des Sciences\footnote{%
W. R. Thompson, \textit{Th\'{e}orie de l'action des parasites entomophages},
C. R. Acad. Sci. Paris 174, 1201-1204, 1433-1435, 1647-1649, 175, 65-68.
1922. See also R. A. Wardle and P. Buckle, \textit{The Principles of Insect
Control}, Longmans, Green \& Co., 1924.}, in which a formula is developed
for the proportion of a population attacked by parasites in a given
generation -- recognized as \textit{the equation of the law of simple
autocatakinetic growth}. It is at this precise juncture -- having pointed
out the inherent limitations of this formula, particularly regarding the use
of the vague concept of a generation as a sort of time unit, as well as the
equally nebulous notion of a per-generation multiplication rate for both
species -- that Lotka introduces what is known today as the Lotka-Volterra
model. He presents it as a dynamic, real-time reinterpretation of the
problem posed by Thompson: \textit{In view of the doubtful features in
Thompson's formula which have been indicated above, it appears desirable to
attack his problem in quantitative parasitology from another angle. We may
do this by following the general method which has here been set forth and
exemplified}. Then, with disarming simplicity -- following a brief paragraph
punctuated twice by an \textquotedblleft is evidently\textquotedblright\
(used, as one might guess, to justify the two non-linear terms in the model)
-- the author introduces the two famous equations, preceded by a third
\textquotedblleft we have evidently\textquotedblright . These equations are
reproduced below, retaining their original layout and notation:

\begin{equation}
\left. 
\begin{array}{c}
\dfrac{dN_{1}}{dt}=r_{1}N_{1}-kN_{1}N_{2} \\ 
\dfrac{dN_{2}}{dt}=KN_{1}N_{2}-d_{2}N_{2}%
\end{array}%
\right\}  \tag{27}
\end{equation}%
Note, in passing, the closing brace on the right -- a matter of logical
deduction; the choice between an opening or a closing brace is almost akin
to the technical debate over whether to drive on the left or the right!

\vspace*{0.2cm}

\noindent Next, after expanding the function $k$ as a series in $N_{1}$ and $%
N_{2},$ the author initially settles for an approximation of the model,
arriving at what is really known today as the Lotka-Volterra model. He soon
notes the absence of a linear term in $N_{2}$ (resp. $N_{1})$ in the first
(resp. second) equation -- anticipating what is now referred to as the
non-hyperbolic case in the study of the system in the vicinity of the
coexistence equilibrium: \textit{It will be observed that the
\textquotedblleft diagonal\textquotedblright\ terms in the linear part of} $%
(27),(29)$ \textit{[system obtained after expansion of }$k$ \textit{as power
series in }$N_{1}$ \textit{and }$N_{2}$\textit{] are lacking, i.e., there is
no linear term containing} $N_{2}$ \textit{in the first equation of} $(27)$ 
\textit{and none containing} $N_{1}$ \textit{in the second. This gives rise
to an exceptional case to which the general solution given in Chapter VI is
not applicable}.

\vspace*{0.2cm}

\noindent The rest is well known: dividing $dN_{1}/dt$ by $dN_{2}/dt,$
integration, shifting the equilibrium, deriving the famous first integral,
and finally, numerically plotting the course of events: \textit{By giving
successively different values to the arbitrary constant [of integration] }$M$%
\textit{\ a family of closed curves is obtained for the plot of [the
integral, expanded by Taylor's theorem]} $(34)$ \textit{in rectangular
coordinates, as indicated in figure }$13$ \textit{[below].}

\bigskip

\noindent Digital plot -- but what did that term actually mean a century
ago? One can easily imagine Mr. Lotka, a table of logarithms in hand,
carefully plotting specific values {}{}onto graph paper, then making several
attempts to smooth out the line -- using a wooden French curve -- to mimic
the ovoid shape! If this contour line were a handwritten signature, it would
be just like Tom Ripley (Alain Delon) attempting to forge Philippe Greenleaf
(Maurice Ronet)'s identity in Purple Noon!

\bigskip

\noindent The author then finds reassurance in noting that this cyclical
behavior aligns with observations made as early as the late 19th century by
Leland Ossian Howard, Chief of the Bureau of Entomology at the U.S.
Department of Agriculture; however, he also points out that the conclusions
reached by Thompson did not anticipate such behavior. In fact, it is
precisely this predicted long-term extinction of both host and parasite -- a
scenario envisioned by Thompson -- that leads Lotka to examine this
possibility in the following paragraph. But first, in the interest of
scientific rigor, he returns to his simplified model -- post-approximation
-- and makes the following observation regarding the higher-order terms in $%
N_{1}$ and $N_{2}$ that were previously neglected: \textit{When they are
taken into account it is found that, in general, the system of closed curves
in figure} $13$ \textit{is replaced by a spiral winding about the second
equilibrium point (see fig.} $14$ \textit{[right at the bottom]).} \textit{%
The process is still oscillatory, but, in general, it is the nature of a
damped oscillation. For detail of this more exact treatment the reader must
be referred to the original literature}.

\begin{center}
\includegraphics[scale=1]{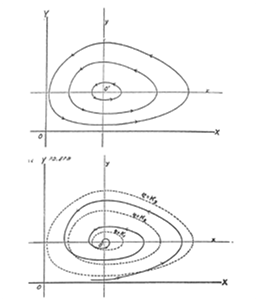}

{\small Some plots of the phase portrait for the Lotka-Volterra model [3,
pp. 90-91].}

\bigskip
\end{center}

\noindent The author then makes a reference -- for once -- to the \OE uvre
of Poincar\'{e} (as well as to Picard's Trait\'{e} d'Analyse), though he
stops short of classifying the equilibrium point as a focus, as Poincar\'{e}
himself would have done. It would, in fact, be intriguing to imagine --
perhaps through a fictional article -- how the founding father of the
qualitative theory of differential equations might have approached the
Lotka-Volterra model! Without presuming to step into Poincar\'{e}'s shoes,
one might -- given his highly distinctive, demonstrative style -- surmise
that, regarding the coexistence equilibrium, he would likely not have deemed
the result significant enough to be termed a theorem. Instead, the
universalist scientist would simply have stated: \guillemotleft\ I say that
this singular point is a center \guillemotright , followed by an 
\guillemotleft\ Indeed... \guillemotright\ and concluding with his signature 
\guillemotleft\ Q.E.D. \guillemotright\ (or, in French, C.Q.F.D.) -- though
here, one might interpret it differently: Ce Qui Fait D\'{e}bat -- that
which sparks debate!

\vspace*{0.2cm}

\noindent Consequently, by raising the issue of the potential extermination
of one species by another -- leading to the former's disappearance -- Lotka
revisits an earlier piece of work. Although he does not name it, it is
clearly his analytical note on certain rhythmic relationships in organic
systems, published in $1920$ in the Proceedings of the National Academy of
Sciences\footnote{%
A. J. Lotka, \textit{Analytical Note on Certain Rhythmic Relations in
Organic Systems}, Proc. Natl. Acad. Sci. U.S.A. 6 (7): 410--415, 1920.}. It
is through this note that we realize one of the very first examples of a
predator-prey model -- if not the first -- considered by Lotka within the
general framework of systems of ordinary differential equations, is one in
which the prey is a plant -- \textit{deriving its nourishment from a source
presented in such large excess that the mass of the source may be considered
constant during the period of time with which we are concerned} -- while the
predator is a herbivorous animal. The contrast with the classic hare/wolf
scenario suggests that not only can a herbivore be considered a predator,
but so too can grass -- in more ways than one. In other words, as long as
the mysteries of consciousness remain unsolved, one cannot simply
\textquotedblleft snub\textquotedblright\ a living being -- no matter how
docile it may seem (assuming that term even holds any meaning in the
ruthless world of the struggle for life) -- by stripping it of the status of
predator, however unflattering that label might be!

\bigskip

\noindent Finally, when Lotka introduces a section regarding the addition of
a third species, one naturally expects an analysis of a three-level food
chain: prey, predator, and superpredator. It is well understood that
studying the primary behavioral modes of such a system requires the use of
highly sophisticated tools from bifurcation theory. For a logistic prey and
Holling type II (super)predation, the system can exhibit -- in addition to
stationary or cyclic coexistence equilibria -- chaotic behavior, arising
from a Hopf bifurcation and a degenerate homoclinic bifurcation within the
prey-predator subsystem. Ultimately, it turns out that the third species
introduced by Lotka was, in fact, a second type of prey for the predator. In
other words, it's as if the predator had switched restaurants -- and this
time, it's being presented with a menu offering a wider selection! The
conclusion, however, is counterintuitive: while one might naturally assume
that this new scenario would reduce the predator's voracity toward the
original prey, under certain circumstances, the introduction of this
additional food source could actually lead to the total extermination of the
primary prey source! The implications of this phenomenon for the field of
fisheries are equally compelling: \textit{It has been pointed out that in
sea fisheries the accompanying presence of a common fish may cause the
extermination of a rarer species which, were it present alone, would be
protected by its very scarcity, since this would make fishing unprofitable.
But the more abundant fish continues to render a balance of profit from the
trawling operations, and thus the rarer species, so long as any of it
remains, is gathered in with the same net that is cast primarily for common
species}.

\vspace*{0.2cm}

\noindent What would D'Ancona have said? And, incidentally, what exactly was
Volterra's approach to what is known today as the Lotka-Volterra model?

\vspace*{0.2cm}

\noindent In Volterra's \OE uvre, the model is the subject of the second
section of the first part, titled -- in literal translation -- \textit{%
(Biological association of)} \textit{two species one of which feeds upon the
other} (where species should be understood as animal species). The system is
presented on page $22$ as follows:

\begin{equation*}
(A_{1})\ \ \ \ \frac{dN_{1}}{dt}=\left( \varepsilon _{1}-\gamma
_{1}N_{2}\right) N_{1}\ \ \ \ \ \ \ \ (A_{2})\ \ \ \ \frac{dN_{2}}{dt}%
=\left( -\varepsilon _{2}+\gamma _{2}N_{1}\right) N_{2}
\end{equation*}%
While Lotka provides an analysis in barely a page to arrive at the phase
portrait, Volterra -- true to the rigor of a mathematical physicist --
expands upon it over several pages. In total, he devotes no fewer than
twenty-six pages to a comprehensive treatment of the model; some of the
drawings that serve as the basis for the construction of his
\textquotedblleft fluctuation diagram\textquotedblright\ (figures below) are
worthy of a sketch from Leonardo da Vinci's Codex Atlanticus! Furthermore,
the three laws underlying the solution curves -- namely, the law of the
periodic cycle, the law of the conservation of averages, and the law of
their disturbance -- bear a curious resemblance to their Keplerian
counterparts! The author does not explicitly mention this analogy, leaving
it to the reader to experience that sense of d\'{e}j\`{a} vu for themselves.
It is precisely the third law -- which, under certain conditions (the limits
of which the author outlines in the fifth paragraph), favors the prey --
that could be considered the answer to D'Ancona's question. The author also
takes care to point out that Charles Darwin already had an intuitive grasp
of this phenomenon -- specifically regarding the law of the perturbation of
averages -- when he wrote in his \OE uvre on the origin of species: \textit{%
The amount of food for each species of course gives the extreme limit to
which each can increase; but very frequently it is not the obtaining food,
but the serving as prey to other animals which determines the average
numbers of a species. Thus, there seems to be little doubt that the stock of
partridges, grouse and hares on any large estate depends chiefly on the
destruction of vermin. If not one head of game were shot during the next
twenty years in England, and, at the same time, if no vermin were destroyed,
there would, in all probability, be less game than at present, although
hundreds of thousands of game animals are now annually shot}.

\begin{center}
\includegraphics[scale=1]{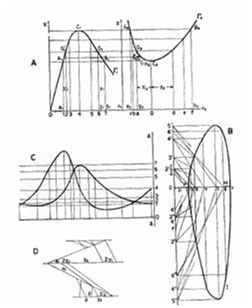} %
\includegraphics[scale=1]{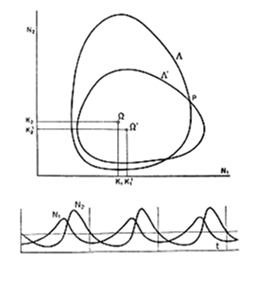}
\end{center}


\begin{center}
{\small Collection of some solution plots for the Lotka-Volterra model [4,
pp. 35, 40, 47].}

\bigskip
\end{center}

\noindent Further on in his work, Volterra brings out the heavy artillery
when addressing biological associations involving any number of species --
whether they are competing for the same food source or serving as a food
source for one another. Yet, a nuance is in order here: all the systems
considered are quadratic and possess a diagonal linear part -- with the
exception of one isolated case involving forced fluctuations, which falls
under the category of non-autonomous systems. This stems from the assumption
that the probability of an encounter between two individuals from different
species is always proportional to the product of the populations of those
two species. Simply quadratic? It is worth noting that a complete
topological classification of the global phase portraits for planar
quadratic systems remains elusive; it continues to be stymied by the second
part of Hilbert's $16$th problem -- for which, in the quadratic case, all
that is currently known is that $H(2)\geq 4.$ Furthermore, the distinction
Volterra draws between an even and an odd number of species $n$ is as
original as it is intriguing. When $n$ is even, the implicit parallel
between such biological associations and Hamiltonian systems in celestial
mechanics becomes clear to the reader -- particularly as the text touches
upon the commensurability of periods, or the superposition of $n/2$ (the
number of degrees of freedom) undamped fluctuations, each with its own
period. It should be noted, however, that for an odd number $n,$ the law
excluding any bounded coexistence of species must be treated with caution in
the general case, as it is known -- for instance -- that a three-level food
chain could easily become trapped within a strange attractor. Indeed, when
Volterra undertook the perilous task of generalizing his three fundamental
laws to biological associations involving an arbitrary number of species, he
found it necessary to exclude super-predation from the landscape --
effectively reducing the problem to an even number of species -- in order to
derive a general, albeit nuanced, version of his third law. Ultimately, it
becomes clear that Volterra's perspective aligned well with the analysis of
associations that could be likened to Liouville-integrable Hamiltonian
systems, whereas super-predation -- even among as few as three species --
was viewed as a \textit{perturbation} that precluded the formulation of
general laws. One might even suggest that he lacked a biological equivalent
to KAM theory (named -- as we know -- for Kolmogorov, Arnold, and Moser)
that would have enabled him to promulgate a universal law governing all
forms of the struggle for life. \textit{Yes, we KAM!}

\section{Epilogue: Let's go (re)see Metropolis, the film!}

\noindent Note that, mathematically, the Lotka-Volterra model is one of the
\textquotedblleft minimalist\textquotedblright\ representatives of the class
of coupled, autonomous, planar, nonlinear differential systems. This does
not, however, imply that solving it is a trivial matter. In a certain sense,
the differential equation proposed by Joseph Liouville in the $19$th century
is far simpler -- being a first-order scalar equation (albeit
non-autonomous) -- yet its solution cannot be reduced to mere quadratures.
Furthermore -- and this is in no way intended to diminish its scientific
significance -- the predator-prey model and its associated analysis
represent only a tiny fraction -- perhaps even an almost insignificant
detail -- of Lotka's masterful \OE uvre. His profound, intellectual
exploration of concepts such as consciousness -- a topic more relevant than
ever, given the rise of artificial intelligence and the quantum revolution
-- is infinitely deeper than the algebraic and technical manipulations
required to plot the model's characteristic ovoid curves. The same holds
true for Volterra, whose proposal and analysis of models governing
interspecies interactions arose merely from a fortunate set of
circumstances. It therefore becomes clear that the Lotka-Volterra equations
in population dynamics should not be placed on the same footing as, for
example, the Schr\"{o}dinger equation in quantum mechanics -- which was
developed in the same year. Moreover, given the vastness and depth of their
respective contributions, it would be reductive -- and perhaps even
disrespectful to the authors -- to frame the Lotka-Volterra model as a major
intellectual breakthrough, especially when one considers that, a decade
earlier, Albert Einstein had already fundamentally transformed our worldview
with his theory of general relativity. It would therefore be a caricature to
debate the authorship of the predator-prey model in the same vein as, for
instance, the discovery of infinitesimal calculus and the underlying
fundamental theorem. And to think that some authors persist in deliberately
using the denomination Volterra-Lotka -- as opposed to the classic
Lotka-Volterra -- a variation that, it must be said, loses none of the
original's pleasing euphony! In simpler terms -- though the animal kingdom
might well object to such an oversimplification of its behavior -- anyone
who knows what a derivative and predation are, with a modicum of common
sense, could have mathematically described the daily lives of prey and
predators using those two famous equations; indeed, Lotka and Volterra
themselves would not disagree. In fact, upon learning of similar research
conducted across the Atlantic, Volterra merely acknowledged it in a brief
footnote. What he rightly claimed as his own, however, was the broader
framework of biological associations and the various laws governing them --
the true focus of his work -- which extended well beyond the specific
response he owed to D'Ancona. The rest is well known: the Generalized
Lotka-Volterra Models and their century-long history! Unfortunately, the
original work by Lotka and Volterra remains largely unknown within academia
-- in the sense that scholars rarely return to the primary sources,
preferring instead to refer to intermediate papers; furthermore, when the
names of the two authors are mentioned, they are almost exclusively
associated with the two simple equations that have become, in effect, their
signature.

\bigskip

\noindent But if the Lotka-Volterra model is so simple, why is it so
fascinating? It is precisely this -- the almost childlike simplicity of the
coupling between two modes of evolution that are mathematically trivial yet
existentially polar opposites: the flourishing of prey in the absence of
predators, and the painful extinction of predators when prey is scarce. From
this coupling emerges a magnificent, \textit{ticking clock} that distributes
pleasure and suffering equitably between the two populations. It is this
very simplicity that captivates anyone encountering such a differential
system in a basic course on the qualitative theory of differential
equations. We know what follows: one might move on to the van der Pol model,
and then -- in a liberating leap, unfettered by the Poincar\'{e}-Bendixson
theorem -- step out of the plane and into ambient space, perhaps by
introducing the Lorenz model, with its attractor that is as strange as it is
familiar!

\newpage

\noindent Today, the predator-prey model (and its variants) is not
necessarily treated in the same way as it was originally by Lotka and
Volterra. Both the terminology and the qualitative tools have evolved. Just
as we once learned to stand upright and free our hands, we have moved beyond
the fruitless pursuit of explicit solutions to these differential equations;
our primary instinct now is to linearize the system in the neighborhood of
its two equilibria. The Hartman-Grobman theorem -- a gem of the qualitative
theory of differential equations -- allows us to immediately determine the
topological nature of the extinction equilibrium. We therefore continue to
refer to it as a (topological) saddle, even though this implies the
juxtaposition of four hyperbolic sectors. The coexistence equilibrium, by
contrast, proves to be non-hyperbolic; it appears as a center for the
linearized system. Following a transition to polar coordinates and some
algebraic manipulation, combined with a subtle application of the Ascoli
lemma, we know that the addition of non-linear terms, while it might fail to
preserve the topological nature of the equilibrium (as in a trivial case
noted by Poincar\'{e} involving certain axial symmetries), it could just as
easily transform the equilibrium into a focus (either attractive or
repulsive) or -- most fascinatingly -- into a center-focus configuration,
where an infinite number of limit cycles emerge from nowhere to accumulate
around the equilibrium point. For over a century, it has been known that
this latter scenario cannot occur in an analytic vector field -- and, by
extension, in a polynomial one. And it is at this precise moment that the
constant of motion -- viewed as a Lyapunov function -- settles the question
of potential attraction or repulsion, ruling out any spiral nature of the
trajectories and definitively confirming their cyclical character in the
vicinity of the coexistence equilibrium. Naturally, the positivity of the
solutions (i.e., the absence of extinction) -- even if only in a theoretical
sense, starting with a small initial number of prey and predators to set the
stage for the struggle for life -- as well as the boundedness and global
nature of these solutions, are underlying issues that cannot be ignored if
one wishes to construct a reasonably comprehensive narrative arc around the
Lotka-Volterra model.\footnote{\textit{We draw the French-speaking reader's
attention to (and invite to edit) the Wikipedia page for the Lotka-Volterra
model, where -- following linearization in the vicinity of the coexistence
equilibrium and the identification of two purely imaginary eigenvalues -- a
conclusion regarding the nature of that equilibrium is reached without any
justification. The English version is more precise, yet it fails to account
for the possibility of a center-focus.}}

\bigskip

\noindent From a pedagogical standpoint, it appears that the Darwinism of
scientific gems has propelled the Lotka-Volterra model -- within the field
of population dynamics -- to the forefront of models taught at the
university level, much like the van der Pol model in circuit theory. This is
due to the striking contrast between the simplicity of the equations and the
richness of the qualitative tools employed to study them; the model itself
serves, in essence, as a pretext for testing one's mastery of these tools.
Furthermore, the lessons derived from such an analysis offer interpretations
that extend well beyond the model's traditional disciplinary boundaries.
Poetically, within our collective imagination -- evoking the eternal tragedy
of the struggle for life -- everything seems to call to mind the
protagonists of the Lotka-Volterra model: the prey and the predator, both
timeless, mythical beings. And as Anatole France might have put it -- the
great man of letters to whom Lotka refers three times in his work, and to
whom the author of this note paid tribute by commemorating the centenary of
his death through a kind of mathematical-literary fiction\footnote{%
F. Zinoun, \textit{Bourbaki, or How Anatole France Reinvented Existential
Quantification}, in French, arXiv:2410.09553 [math.HO] (2024).}, \textit{%
they don't equal in grace and poetry the dullest satyr, the stoutest fawn of
Sicily or Thessaly. But they are still demigods!}

\bigskip

\noindent Finally, Metropolis -- the 1926 novel by Thea von Harbou, followed
by Fritz Lang's 1927 adaptation -- a masterpiece of silent cinema and German
expressionist (or, more accurately, Neue Sachlichkeit -- New Objectivity)
science fiction. As previously noted, the intention here is not to establish
any formal link -- let alone to mathematize anything -- between the
predator-prey model and the metropolitan dystopian societal structure. Yet,
we mathematicians might, with a touch of pretension, attempt to express
through equations the interaction between the labor force of the lower city
(the hands) -- which evolves according to a logistic model, generating the
city's wealth while suffering physical exhaustion and mental alienation --
and the accumulation of capital and its associated luxuries enjoyed by the
elite (the brain), alongside the costs required for the city's design and
maintenance. The mediating element (the heart) acts as a control function,
regulating both the working class's resentment toward the elite and the
bourgeoisie's fear of being \textit{preyed upon by the workers} -- a concept
that brings to mind the work of the centenarian philosopher Michel Foucault.
The narrative offers a message of hope and trust, warning against social
insurrection and appealing to the \textit{good intentions} of both sides of
the city; as Voltaire might have said, \textit{there is nothing here that
necessitates the destruction of Metropolis!} Functioning, in effect, as a
shared utility function, this might invite the application of game theory;
meanwhile, more excitable observers might seize upon the breaking point --
triggered by the humanoid robot -- as the perfect pretext to invoke Ren\'{e}
Thom's catastrophe theory! Yet, as we know, a mathematical model -- no
matter how elaborate -- cannot capture the symbolic, aesthetic, and human
dimension of the \OE uvre. It is precisely this human dimension -- which
transcends any system of equations and, fortunately, eludes the imperialism
of mathematicians and their formidable weapon of mass modeling -- that
brings us back to our \textit{humanitude}, a term dear to Albert Jacquard,
as appeared in his \textit{H\'{e}ritage de la libert\'{e}}. Like a Red
Circle, it is what brought us together -- a century after their creation --
around the scientific, literary, and cinematic \OE uvre, leading us to draw
analogies that are as delightful as they are bewildering. Named word of the
year by the Cambridge Dictionary, \textit{human} might well be the word for
the entire millennium. And as we mark the ninth centenary of Averroes, we
continue to indulge in fantasies as a way of asserting our humanity. It's
our best alibi -- and that's just fine!

\bigskip



\newpage \bigskip \bigskip \bigskip \bigskip \vspace*{1cm}

\begin{center}
*****

\bigskip
\end{center}

\textit{Just as I was finalizing (a first version of) this note and
preparing to submit it to arXiv, the news broke: the Riemann hypothesis had
allegedly been proven with the help of Claude -- Anthropic's language model
-- with the proof (comprising about 17 million lines of Lean code) having
been computationally verified, according to a joint statement from the Lean
FRO and the Mathlib Initiative. To recap: just as the Holy Grail of number
theory now seems within the community's reach -- and waiting for P vs. NP,
the resolution of which could simply be a matter of (polynomial!) time -- a
member of that community was busy celebrating the centenary of a few simple
equations, a novel, and a silent film. Feeling somewhat perplexed after
watching a handful of the countless videos on the subject that were flooding
the web, I simply offered this brief, tongue-in-cheek comment -- invoking a
few lines from the lyrics of \textquotedblleft Manchester,
England\textquotedblright ,\ sung by George Berger (Treat Williams) in the
1979 film adaptation of Hair, as he marched toward the Lockheed C-130
Hercules, bound for the unknown: }

\bigskip

\textit{(...)}

\textit{And I'm a genius genius}

\textit{I believe in God}

\textit{And I believe that God}

\textit{Believes in Claude}

\textit{(...) }

\bigskip

\begin{flushright}
--- \textit{F. Zinoun}

\vspace{0.2cm}

\textit{Rabat, Fall 2026}
\end{flushright}

\textit{\bigskip }

\newpage

\begin{center}
\bigskip 
\setcounter{page}{1} \setcounter{section}{0} \setcounter{footnote}{0}

\vspace*{0.2cm} \thispagestyle{empty}

\bigskip

\bigskip

\bigskip

\bigskip

{\huge 100 ans de Lotka-Volterra,}

\vspace{0.3cm}

{\huge de van der Pol}

\vspace{0.4cm}

{\huge et de... Metropolis !}

\bigskip

\bigskip

\bigskip

\bigskip

{\small par}

\vspace{0.1cm}

F. Zinoun

\vspace{0.3cm}

{\small D\'{e}partement de Math\'{e}matiques}

{\small Facult\'{e} des Sciences de Rabat, Maroc}

{\small f.zinoun@um5r.ac.ma}

\bigskip

\bigskip

\bigskip

\bigskip

\bigskip

\bigskip

\bigskip

\bigskip

\bigskip

\includegraphics[scale=0.75]{Metropolis.png}

\newpage
\end{center}

\vspace*{2.5cm}

\begin{flushright}
\textit{\textquotedblleft Le m\'{e}diateur entre le cerveau et les mains, ce
doit \^{e}tre le c\oe ur.\textquotedblright }

\vspace{0.2cm}

--- \textit{Thea von Harbou}

\textit{Metropolis}

\textit{Berlin, 1926}
\end{flushright}

\textit{\bigskip }

\newpage

\vspace*{2.8cm}

\textit{Il ne s'agit pas de c\'{e}l\'{e}brer ici un centenaire au sens
strictement calendaire du terme. Il ne s'agit pas non plus de faire un
quelconque lien, via le mod\`{e}le de lutte des classes de Goodwin, entre le
mod\`{e}le pr\'{e}dateur-proie et le mod\`{e}le soci\'{e}tal de la ville
futuriste et dystopique de von Harbou [1]. Et puis ce serait trop imag\'{e}
de voir en le mod\`{e}le de van der Pol [2] le battement du c\oe ur qui
devrait servir de m\'{e}diateur entre le cerveau et les mains de la soci\'{e}%
t\'{e} (!) Enfin, il ne s'agit surtout pas de discuter de la paternit\'{e}
du mod\`{e}le de Lotka-Voletrra [3,4], d\'{e}bat s'av\'{e}rant -- pour des
raisons qui deviendront claires par la suite -- inutile et m\^{e}me d\'{e}nu%
\'{e} de sens. Il s'agit plut\^{o}t d'une nouvelle et br\`{e}ve immersion
dans l'\OE uvre, \'{e}vitant tant que possible le simple overview, avec un
regard subjectivement litt\'{e}rateur, et avec la permission du lecteur
exigeant, mais un peu indulgent, quelques analogies pour le moins surr\'{e}%
alistes et d\'{e}lirantes !}

\bigskip

\bigskip

\bigskip

\noindent{\small [1] Thea von Harbou, \textit{Metropolis}, Berlin, August
Scherl Verlag, 1926, 273 p.}

\vspace*{0.2cm}

\noindent {\small [2] Balthasar van der Pol, \textit{On \textquotedblleft
Relaxation-Oscillations\textquotedblright }, The London, Edinburgh, and
Dublin Philosophical Magazine and Journal of Science, 2, 978-992, 1926.}

\vspace*{0.2cm}

\noindent{\small [3] Alfred J. Lotka, \textit{Elements of Physical Biology},
Williams \& Wilkins Company, Baltimore 1925.}

\vspace*{0.2cm}

\noindent {\small [4] Vito Volterra, \textit{Variazionie fluttuazioni del
numero d'individui in specie animali conviventi}, Memorie della Reale
Accademia Nazionale dei Lincei, Classe di Scienze Fisiche, Matematiche e
Naturali, Serie 6 II (3), S. A. Tipografica Leonardo da Vinci, Citt\`{a} di
Castello, 85 pp., 1926.}

{\small \bigskip }

\bigskip \newpage

\ \ \vspace*{2.8cm}

\ \ \ \textit{Au menu .. }

\bigskip \bigskip

1. Prologue : Lotka litt\'{e}rateur, Volterra l\'{e}gislateur !

\bigskip

2. De la d\'{e}finition dans l'\OE uvre de Lotka

\bigskip

3. Le qualitatif chez Lotka et Volterra

\bigskip

4. Le pr\'{e}dateur et la proie tels qu'ils apparaissent sur les registres
officiels

\bigskip

5. Le pr\'{e}dateur et la proie au Paradis \textit{(Le r\'{e}cit du lion)}

\bigskip

6. De la validit\'{e} du mod\`{e}le de Lotka-Volterra :

\ \ \ \ Gause sur les pas de van der Pol

\bigskip

7. De la cyclicit\'{e} de la vie : \textit{In Bed}, de Rare Earth (Get
Ready, $1969)$

\bigskip

8. Le mod\`{e}le herbivore de Lotka et le mod\`{e}le carnivore de Volterra

\bigskip

9. \'{E}pilogue : Allons (re)voir Metropolis, le film !

\bigskip

\newpage

\section{Prologue :\newline
Lotka litt\'{e}rateur, Volterra l\'{e}gislateur !}

\noindent \textit{\guillemotleft\ Voil\`{a} un homme qui a fait de son mieux
pour ennuyer deux ou trois cents de ses concitoyens{\tiny \ }; mais son
intention \'{e}tait bonne, et il n'y a pas l\`{a} de quoi d\'{e}truire Pers%
\'{e}polis. \guillemotright }

\bigskip

\noindent C'est par cette citation de Voltaire, \`{a} travers son personnage
dans \textit{Le Monde comme il va}, le Scythe Babouc, qu'Alfred Lotka marque
la page de garde de ses \textit{\'{E}l\'{e}ments de Biologie Physique}. On
sait que Babouc venait d'assister dans les plus beaux temples de Pers\'{e}%
polis \`{a} une assembl\'{e}e, o\`{u} un mage \textit{parla longtemps du
vice et de la vertu, divisa en plusieurs parties ce qui n'avait pas besoin d'%
\^{e}tre divis\'{e}, prouva m\'{e}thodiquement tout ce qui \'{e}tait clair,
et enseigna tout ce qu'on savait}. De l'autod\'{e}rision donc, et l'on
reconnait tout de suite -- puis on s'en rend davantage compte \`{a} mesure
que l'on avance dans le trait\'{e} -- le talent de litt\'{e}rateur chez
Lotka, le savant-\'{e}crivain, unissant la rigueur scientifique \`{a} la
beaut\'{e} de l'expression. Cette qualit\'{e} de litt\'{e}rateur, exig\'{e}e
chez un savant, a fait d'ailleurs l'objet d'un billet publi\'{e} r\'{e}%
cemment par notre confr\`{e}re Fouad Laroui, \'{e}voquant \textit{l'Homme
parfait} d'Ibn `Arab\={\i}, et qui avait fait quelque bruit au sein de l'Acad%
\'{e}mie du Royaume...

\vspace*{0.2cm}

\noindent D\`{e}s l'ouverture, apr\`{e}s une d\'{e}dicace \`{a} la m\'{e}%
moire de son Professeur John Henry Poynting, Lotka se livre \`{a} une
discussion presque philosophique quant \`{a} l'int\'{e}r\^{e}t m\^{e}me de r%
\'{e}diger une pr\'{e}face ! Cette derni\`{e}re est d\'{e}finie comme \'{e}%
tant \textit{cette partie d'un livre qui est r\'{e}dig\'{e}e en dernier, plac%
\'{e}e en premier, et lue le moins} (!) Ce faisant, pour la justifier, il
est amen\'{e} \`{a} r\'{e}diger une pr\'{e}face \`{a} La pr\'{e}face, et se
laisse admirablement pi\'{e}ger par le paradoxe de Josiah Royce sur
l'infinie succession de cartes, chacune contenant en son sein sa propre r%
\'{e}plique \`{a} une \'{e}chelle r\'{e}duite. En langage moderne, on ferait
aujourd'hui plut\^{o}t r\'{e}f\'{e}rence \`{a} l'autosimilarit\'{e} d'une
fractale...

\vspace*{0.2cm}

\noindent Vito Volterra, quant \`{a} lui, se montre pragmatique d\`{e}s le d%
\'{e}but, du moins dans l'\OE uvre dont il est question ici. Il a re\c{c}u
une question claire de la part de son (future) gendre, le naturaliste
Umberto D'Ancona, concernant \textit{les statistiques [que celui-ci] faisait
dans la p\^{e}che maritime avant, pendant et apr\`{e}s la Guerre, [lui]
demandant s'il serait possible de donner une explication math\'{e}matique
aux r\'{e}sultats [obtenus] quant aux pourcentages des diff\'{e}rentes esp%
\`{e}ces en ces diff\'{e}rentes p\'{e}riodes}. L'\'{e}minent math\'{e}%
maticien rentre donc imm\'{e}diatement dans le vif du sujet et ne tarde pas 
\`{a} annoncer qu'il a formul\'{e} et r\'{e}solu le probl\`{e}me, \'{e}%
tablissant ainsi ses fameuses lois, que le lecteur croyant prendrait pour
les Dix Commandements de la dynamique des populations !

\vspace*{0.2cm}

\noindent Volterra aurait bien pu r\'{e}pondre ironiquement \`{a} D'Ancona,
comme avait fait le grand po\`{e}te et philosophe Abou l-`Al\={a}' al-Ma`arr%
\={\i} en r\'{e}ponse \`{a} la lettre du th\'{e}ologien Ibn al-Q\={a}reh',
avec sa Divine Com\'{e}die mill\'{e}naire, \textit{L'\'{E}p\^{\i}tre du
Pardon}. Avant de proposer le mod\`{e}le et d'en d\'{e}duire les lois, il
aurait bien pu endosser \`{a} son coll\`{e}gue le costume d'une minuscule cr%
\'{e}ature biologique, et le faire vivre l'horreur quotidienne de la lutte
pour la vie dans les fins fonds marins. Au point de le faire douter de la
beaut\'{e} per\c{c}ue par le premier \oe il schopenhauerien, de la pr\'{e}%
dation comme processus n\'{e}cessaire \`{a} l'\'{e}volution, et de l'Homme
comme \textit{fleuron} de cette m\^{e}me \'{e}volution, comme disait le p%
\`{e}re Teilhard de Chardin. Mais en fait, ayant justement re\c{c}u la requ%
\^{e}te de la part de son \textquotedblleft beau-fils\textquotedblright , et
loin de faire la psychanalyse de l'\'{e}cheveau des relations
intra-familiales, il semble que Volterra, avec l'orthodoxie dont il a trait%
\'{e} le probl\`{e}me, ait \'{e}t\'{e} davantage guid\'{e} par le souci de
confirmer son talent de math\'{e}maticien envers son \textquotedblleft
proche\textquotedblright\ que par un r\'{e}el souci d'expliquer les
fluctuations des diff\'{e}rentes esp\`{e}ces maritimes dans l'Adriatique. Il
mod\'{e}lise, analyse, dicte ses lois fondamentales, et valide. L'affaire
est close.

\section{De la d\'{e}finition dans l'\OE uvre de Lotka}

\noindent\textit{\guillemotleft\ Truth comes out of error more readily than
out of confusion. \guillemotright }

\vspace*{0.2cm}

\noindent C'est par cette citation de Francis Bacon que Lotka entame son
premier chapitre concernant les d\'{e}finitions. Et puis la d\'{e}finition
dans la d\'{e}finition : \textit{A definition is a purely arbitrary thing}.
Il se livre ensuite \`{a} la discussion de la notion d'exp\'{e}dience quant
au choix de la terminologie, pour finir sur cette belle r\'{e}plique
concernant la d\'{e}finition m\^{e}me de la vie, emprunt\'{e}e \`{a} Sir
William Bayliss:

\vspace*{0.2cm}

\noindent \textit{If asked to define life I should be inclined to do as
Poinsot, the mathematician did, as related by Claude Bernard:
\textquotedblleft If anyone asked me to define time, I should reply: Do you
know what it is that you speak of ? If he said Yes, I should say, Very well,
let us talk about it. If he said No, I should say, Very well, let us talk
about something else.\textquotedblright }

\vspace*{0.2cm}

\noindent Le lecteur pointilleux trouvera n\'{e}anmoins un peu surprenant
que, si l'on accorde assez de cr\'{e}dit \`{a} des notions telles l'\'{e}%
volution, l'irr\'{e}versibilit\'{e} ou l'\'{e}quilibre, et on en fait m\^{e}%
me une analyse presque philosophique, l'auteur semble ne pas manifester le m%
\^{e}me int\'{e}r\^{e}t \`{a} (la d\'{e}finition math\'{e}matique de) la
notion de stabilit\'{e}, pourtant centrale et intimement li\'{e}e \`{a} la
notion d'\'{e}quilibre. Aucune r\'{e}f\'{e}rence \`{a} l'\OE uvre
d'Alexandre Liapounov, traduite en fran\c{c}ais et diffus\'{e}e dans le
monde occidental d\`{e}s $1907,$ et qui fait toujours autorit\'{e} quant 
\`{a} la th\'{e}orie moderne de la stabilit\'{e} du mouvement. La r\'{e}f%
\'{e}rence \`{a} ce sujet au trait\'{e} d'analyse d'\'{E}mile Picard de la
fin du XIXe est peu convaincante, l'\'{e}minent math\'{e}maticien devant 
\^{e}tre plut\^{o}t \'{e}voqu\'{e} -- entre autres contributions majeures --
pour sa c\'{e}l\'{e}brissime m\'{e}thode des approximations successives, une
fois que les angoisses existentielles des solutions ont \'{e}t\'{e} dissip%
\'{e}es sur le divan du th\'{e}or\`{e}me de Cauchy-Lipschitz. Mais si la
question de la stabilit\'{e} des \'{e}quilibres est tranch\'{e}e de mani\`{e}%
re dichotomique et sans nuance \textit{(some stable, some unstable)}, on
comprend tr\`{e}s vite lorsque le terme est \'{e}voqu\'{e} pour la premi\`{e}%
re fois, page $59,$ et dans tout le reste, que c'est en fait la stabilit\'{e}
asymptotique dont il est question, comme par exemple dans ce passage, page $%
61:$ \textit{In this case, obviously, equilibrium is stable, since, by
allowing sufficient time to elapse, we can always make the system approach
as near as we please to }$X_{i}=C_{i}$\textit{\ [the equilibrium], for all
values of the subscript }$i\mathit{.}$\textit{\ }Ou encore, un peu plus
loin, page 111 :\textit{\ More than this, it is also stable in the sense
that, if disturbed by a temporary change in the conditions of life (e.g.,
war), it will spontaneously return upon restoration of normal conditions}.
L'auteur fait aussi allusion \`{a} la stabilit\'{e} orbitale et use de sa m%
\'{e}taphore de la ligne de cr\^{e}te pour \'{e}voquer l'instabilit\'{e},
alors qu'il essaie de percer physiquement les myst\`{e}res de la conscience.
On notera cependant, et ceci est tr\`{e}s important, que si une d\'{e}%
finition math\'{e}matique claire de la stabilit\'{e} (et ses nuances) fait d%
\'{e}faut, Lotka fait usage, quoiqu'un peu vaguement, de la notion de m\'{e}%
tastabilit\'{e} d'un \'{e}quilibre, lorsque celui-ci correspond \`{a} un
minimum \textit{relatif} du potentiel thermodynamique. Mieux, l'analyse
qu'il fait de la stabilit\'{e} pages $158$-$159$ nous fait curieusement
penser \`{a} la seconde m\'{e}thode de Liapounov. C'est donc un peu Monsieur
Jourdain qui...

\vspace*{0.2cm}

\noindent Vito Volterra, quant \`{a} lui, ne manque pas de pr\'{e}ciser que
la notion de stabilit\'{e} est entendue dans un sens analogue \`{a} celui de
la stabilit\'{e} des \'{e}quilibres en m\'{e}canique : \textit{Les d\'{e}%
viations de l'\'{e}tat stationnaire peuvent \^{e}tre rendues aussi petites
que l'on veut, pourvu que l'\'{e}tat initial soit suffisamment proche de l'%
\'{e}tat stationnaire}. Tout est dit, il ne manque que le voisinage et le
sous-voisinage !

\vspace*{0.2cm}

\noindent Notons enfin que Lotka ne manque pas de faire aussi l'\'{e}loge de
l'instabilit\'{e} (au sens \'{e}volutif du terme) lorsque, pour clore son
chapitre sur le d\'{e}placement de l'\'{e}quilibre, il conclut :

\vspace*{0.2cm}

\noindent\textit{Indeed, we, of the human race, have good reason to be
mindful of this fact, for the wholly unparalleled rapidity of our scientific
and industrial evolution in past decades is itself the most brilliant
example of instability and its cumulative power as a factor in evolution}.

\vspace*{0.2cm}

\noindent En fait, il \'{e}tait question dans ce chapitre de \textit{cycles
cumulatifs b\'{e}nins}, admirablement exemplifi\'{e}s par l'interaction \'{e}%
volutive entre pens\'{e}e et langage, sciences fondamentales et appliqu\'{e}%
es, \oe il et main. Pour ce dernier exemple, il rappelle dans l'Addenda page 
$439:$

\vspace*{0.2cm}

\noindent\textit{The role of the hands in the evolution of man's
intelligence seems to have been clearly recognized by the Greek philosopher
Anaxagoras (500-428 B.C.) \textquotedblleft He explained man's intelligence
by the power of manipulation that came when the forelimbs were freed from
the tasks of locomotion\textquotedblright\ (W. Durant)}.

\vspace*{0.2cm}

\noindent \textquotedblleft The forelimbs were freed from the tasks of
locomotion.\textquotedblright\ Comment ne pas reconnaitre ici le c\'{e}l\`{e}%
bre \textquotedblleft Il a appris \`{a} se dresser sur ses jambes et a lib%
\'{e}r\'{e} ses mains\textquotedblright\ du Nobel de litt\'{e}rature Najib
Mahfoud dans son \textit{D\'{e}rives sur le Nil}, port\'{e} \`{a} l'\'{e}%
cran par le talentueux Hussein Kamal en $1971$ ? Et comment ne pas \^{e}tre
tent\'{e} par le parall\`{e}le -- ou peut-\^{e}tre le contre-parall\`{e}le
-- entre le monde d'en bas de von Harbou, am\`{e}rement impos\'{e} aux
ouvriers m\'{e}tropolitains, et les bas-fonds dans lesquels l'intelligentsia 
\'{e}gyptienne postr\'{e}volutionnaire a d\'{e}licieusement choisi de
s'enliser ?

\section{Le qualitatif chez Lotka et Volterra}

\noindent Ce titre est quelque peu trompeur. En fait, contrairement \`{a} ce
qu'il laisserait sugg\'{e}rer, il est particuli\`{e}rement interpelant de
constater qu'hormis un r\'{e}flexe primaire de lin\'{e}arisation autour de l'%
\'{e}quilibre, la th\'{e}orie qualitative des \'{e}quations diff\'{e}%
rentielles est quasi absente de l'\OE uvre\footnote{\textit{Par \OE uvre,
nous entendons les trait\'{e}s centenaires et originaux ayant servi de base
pour la r\'{e}daction de cette note, l'auteur ne pouvant pr\'{e}tendre \`{a}
l'exaustivit\'{e} quant \`{a} l'ensemble des travaux de Lotka et de Volterra.%
}} d'Alfred Lotka et de celle de Vito Volterra, quoique toutes les lois
fondamentales \'{e}labor\'{e}es par ce dernier soient de nature qualitative.
On pourrait m\^{e}me se demander si l'\OE uvre d'Henri Poincar\'{e}, v\'{e}%
ritable r\'{e}volution dans le domaine, ait eu un quelconque \'{e}cho chez
notre auteur outre-Atlantique ou celui outre-Alpes. Si le nom de Poincar\'{e}
apparait dans l'\OE uvre de Lotka pages $28,$ $30,$ $92$ et $424$ (et
n'apparait d'ailleurs nulle part dans l'\OE uvre de Volterra), cela ne
semble pas t\'{e}moigner pour autant d'une r\'{e}elle connaissance de (l'\OE %
uvre de) celui qui est \`{a} bien des \'{e}gards consid\'{e}r\'{e} comme le p%
\`{e}re fondateur de la th\'{e}orie qualitative des \'{e}quations diff\'{e}%
rentielles. D\'{e}j\`{a}, concernant la notion de Centre, relevant du cas
non hyperbolique, et qui est au c\oe ur de l'\'{e}tude de ce qui est d\'{e}%
nomm\'{e} aujourd'hui le mod\`{e}le de Lotka-Volterra, Poincar\'{e}, en $%
1885,$ consacre tout le chapitre XI du troisi\`{e}me volet de son M\'{e}%
moire sur les courbes d\'{e}finies par une \'{e}quation diff\'{e}rentielle 
\`{a} ce sujet, et que l'analyse de Lotka et Volterra semble totalement
ignorer. Il n'\'{e}tait certes pas question pour les auteurs d'avoir recours 
\`{a} toute la machinerie math\'{e}matique et qualitative de Poincar\'{e}
pour prouver le comportement cyclique des trajectoires, du moment o\`{u}
l'on pouvait y aboutir par un raisonnement presque scolaire. Mais justement,
ce n'\'{e}tait que le mod\`{e}le de Lotka-Volterra (!){\tiny \ }; et si c'%
\'{e}tait par exemple\ldots\ 

\vspace*{0.2cm}

\noindent On peut aussi trouver presque anecdotique la mani\`{e}re dont les
auteurs \'{e}voquent, par exemple, la non-interception des trajectoires,
sans aucune mention du th\'{e}or\`{e}me de Cauchy-Lipschitz, dont les
racines remontent pourtant \`{a} Leonhard Euler. De mani\`{e}re g\'{e}n\'{e}%
rale, des grands th\'{e}or\`{e}mes relevant de la th\'{e}orie qualitative
des \'{e}quations diff\'{e}rentielles, comme par exemple Poincar\'{e}%
-Bendixson (qui concerne tout particuli\`{e}rement le mod\`{e}le de van der
Pol, voir plus bas), Hartman-Grobman (et l'on fait ici allusion \`{a} la
version analytique de Poincar\'{e} $(1879),$ et non \`{a} la version
topologique de la fin des ann\'{e}es $1950,$ bien entendu), ou encore Dulac
(ou plus correctement Dulac-\'{E}calle-Ilyashenko, apr\`{e}s la d\'{e}%
couverte de la fameuse erreur, r\'{e}sultat intimement li\'{e} au $16$e probl%
\`{e}me de Hilbert), de ces grands th\'{e}or\`{e}mes donc, il semble
qu'aucun n'ait eu l'honneur et le privil\`{e}ge de servir la moindre noble
cause dans l'\OE uvre de Lotka et de Volterra. Il serait par ailleurs r\'{e}%
trospectivement fructueux de mettre ce m\^{e}me arsenal au service d'une v%
\'{e}rification minutieuse des suggestions de Lotka et Volterra, notamment
celles de Volterra concernant ses lois fondamentales, \'{e}nonc\'{e}es de
mani\`{e}re g\'{e}n\'{e}ralis\'{e}e, et l'on dirait m\^{e}me, si l'on peut
se permettre, de mani\`{e}re un peu trop confiante.

\vspace*{0.2cm}

\noindent Notons tout de m\^{e}me que Volterra, dont le raisonnement math%
\'{e}matique est men\'{e} de mani\`{e}re rigoureuse mais totalement
autonome, au risque de proposer un r\'{e}sultat math\'{e}matique d\'{e}j\`{a}
connu, fait intuitivement usage du terme \textit{centre} (resp. cycles) des
fluctuations pour d\'{e}signer l'\'{e}quilibre (resp. les trajectoires
autour) de la coexistence, sans pour autant t\'{e}moigner d'un r\'{e}flexe
ou d'une familiarit\'{e} avec le qualitatif de l'\'{e}poque, comme on peut
constater par exemple au niveau du premier paragraphe de la troisi\`{e}me
partie concernant les interactions biologiques conservatives et
dissipatives, et o\`{u} le premier \'{e}nonc\'{e} n'est autre qu'une cons%
\'{e}quence d'une lin\'{e}arisation \`{a} la Liapounov-Poincar\'{e}. Chez
Lotka, par ailleurs, si l'on note une r\'{e}f\'{e}rence aux travaux d'Adolf
Hurwitz, avec quelque fois un raisonnement qui flirte avec ce qu'on d\'{e}%
nomme aujourd'hui le crit\`{e}re de Routh-Hurwitz (note de bas de page, page 
$61)$, on se trahit tout de m\^{e}me vis-\`{a}-vis du qualitatif lorsqu'on
avance, page $62,$ que c'est la partie lin\'{e}aire du syst\`{e}me -- et
elle seule -- qui d\'{e}cide du sort des trajectoires au voisinage de l'\'{e}%
quilibre : \textit{A point that here deserves particular emphasis is that,
in order to make these distinctions and indications, it is by no means
necessary to have a complete knowledge, or even very extensive information
regarding the functions }$F$\textit{\ [the vector field]. Only the
coefficients of the first (linear) terms in the Taylor expansion of these
functions enters into the [Jacobian] determinant }$D(\lambda ),$\textit{\
and only these need therefore be known to draw the requisite conclusions
regarding the stability and mode of approach of equilibrium.} Ou encore,
page $79,$ et ceci confirme cela, \`{a} moins que l'on se restreigne au
champs polynomiaux (et aujourd'hui, aux champs tout juste de classe $C^{2},$
par un certain th\'{e}or\`{e}me de Hartman $(1960)),$ lorsque tout
comportement oscillatoire est exclu dans le cas d'une matrice jacobienne pr%
\'{e}sentant deux valeurs propres r\'{e}elles de m\^{e}me signe\ldots

\vspace*{0.2cm}

\noindent Notons enfin, et ceci peut paraitre quelque peu surprenant, que
des trois scientifiques dont l'\OE uvre nous occupe dans cette note, celui
chez qui le lecteur pourrait sentir une certaine proximit\'{e} -- pour ne
pas dire familiarit\'{e} -- avec les m\'{e}thodes qualitatives, ou \`{a}
juste titre, les m\'{e}thodes g\'{e}om\'{e}triques, est bien l'ing\'{e}nieur
du Laboratoire de Physique des Philips' Glowlampworks, Balthasar van der
Pol. Certes, van der Pol, dans l'analyse de son mod\`{e}le math\'{e}matique,
n'est pas all\'{e} jusqu'\`{a} construire une boite de Poincar\'{e}%
-Bendixson pour mettre en \'{e}vidence l'existence du fameux cycle limite,
mais la mani\`{e}re dont il use des isoclines pour tracer le portrait de
phase est tout \`{a} fait remarquable. \`{A} contempler la figure $2,$ page $%
984$ du Magazine en question, on ne peut qu'admirer le professionnalisme de
l'auteur et son sens de l'esth\'{e}tique. Le portrait n'a franchement rien 
\`{a} envier aux trac\'{e}s les plus sophistiqu\'{e}s -- n\'{e}anmoins sans 
\^{a}me -- que l'on pourrait commander aujourd'hui \`{a} un ordinateur !

\begin{center}
\includegraphics[scale=1]{van_der_Pol.png}
\end{center}


\begin{center}
{\small Trac\'{e} du portrait de phase du mod\`{e}le de van der Pol [2, p.
984], la l\'{e}g\`{e}re inclinaison vers la droite provenant initialement de
la num\'{e}risation mise en ligne du document.}
\end{center}

\section{Le pr\'{e}dateur et la proie tels qu'ils apparaissent sur les
registres officiels}

\noindent Si la d\'{e}nomination \textquotedblleft mod\`{e}le pr\'{e}%
dateur-proie\textquotedblright\ (et c'est commutatif, on dit aussi proie-pr%
\'{e}dateur) est devenue aujourd'hui presque un automatisme linguistique
chez toute personne amen\'{e}e \`{a} faire de la dynamique de populations,
on peut trouver un peu curieux que ni le terme de \textquotedblleft pr\'{e}%
dateur\textquotedblright\ ni celui de \textquotedblleft
proie\textquotedblright\ ne figure dans l'\OE uvre de Lotka et de Volterra.
Dans de telles associations biologiques (pour reprendre les expressions de l'%
\'{e}poque), les d\'{e}nominations sont assez vari\'{e}es, allant par
exemple pour le pr\'{e}dateur des plus rudimentaires, comme\textit{\ l'esp%
\`{e}ce qui mange (ou se nourrit de) l'autre} (et c'est aussi simple que 
\c{c}a !), \`{a} \textit{l'\'{e}pisite}, ou encore le \textit{saprophyte},
selon le type d'interd\'{e}pendance entre esp\`{e}ces. Par ailleurs, on
pourrait trouver un peu amusant que les pr\'{e}dateurs et les proies soient
respectivement qualifi\'{e}s d'agresseurs et de victimes par Georgi\u{\i}
Gause, de l'Institut Zoologique et du Comit\'{e} Biophysique de l'Universit%
\'{e} de Moscou\footnote{%
G. F. Gause, \textit{V\'{e}rifications exp\'{e}rimentales de la th\'{e}orie
math\'{e}matique de la lutte pour la vie}, Expos\'{e}s de Biom\'{e}trie et
de Statistique Biologique IX, Actualit\'{e}s Scientifiques et Industrielles
277, Hermann \& Cie, Paris 1935.}, laissant comme un air de parti pris chez
le lecteur ne cherchant peut-\^{e}tre \`{a} formuler aucun jugement de
valeur quant \`{a} l'interaction naturelle entre esp\`{e}ces:

\vspace*{0.2cm}

\noindent\textit{Le Cheylete est un veritable tigre parmi les paisibles
troupeaux d'Acariens qui broutent, et ses mouvements d\'{e}cid\'{e}s et
rapides pr\'{e}sentent un contraste marqu\'{e} avec la h\^{a}te sans but ou
la trainasserie rampante de ses victimes. Il peut courir \`{a} reculons,
facilement et vite, s'il juge qu'une retraite soudaine serait prudente ou
bien quand par exemple un petit individu se rencontre avec un autre plus
grand de sa propre esp\`{e}ce. Quoiqu'il n'ait pas d'yeux, il parait se
rendre vivement compte des \'{e}v\'{e}nements dans son voisinage, ce qui
tient sans doute au grand nombre de poils tactiles et de b\^{a}tonnets
sensitifs dont ses pattes sont pourvues. Quand il se nourrit, le Cheylete
saisit n'importe quelle partie de la victime entre ses p\'{e}dipalpes courb%
\'{e}es, qui se ferment alors l'une contre l'autre, comme les lames d'une
pince, avec une prise \`{a} laquelle on ne peut pas \'{e}chapper}.

\vspace*{0.2cm}

\noindent Certes, il faut reconnaitre que nous autres humains, devant une sc%
\`{e}ne de pr\'{e}dation comme celle de type gu\'{e}pard/gazelle, on se
range par empathie du c\^{o}t\'{e} de la proie et l'on se sent m\^{e}me
profond\'{e}ment choqu\'{e} si, de surcro\^{\i}t, la proie \'{e}tait un
petit qui venait d'ouvrir les yeux sur le monde{\tiny \ }; mais quand on r%
\'{e}alise que le pr\'{e}dateur et la pr\'{e}datrice ont eux aussi des
petits \`{a} nourrir (et c'est d'ailleurs beaucoup moins un souci et un mal
de m\^{a}les que de femelles !), on tombe tout juste dans le paradoxe.
Mieux, reconnaissons-le, si devant un bon plat carn\'{e} beaucoup d'entre
nous se sentent soumis \`{a} des injonctions contradictoires entre leur go%
\^{u}t pour la viande et leur amour des animaux, rares sont ceux qui
culpabilisent apr\`{e}s avoir \'{e}limin\'{e} un moustique ou se soucient du
nombre de petits insectes qu'ils ont d\^{u} pi\'{e}tiner en faisant leur
jogging dans le parc d'\`{a} c\^{o}t\'{e} ! Insecticide volontaire ou non,
gazelle ou moustique, on comprend d\`{e}s lors que ce n'est nullement autre
qu'une question d'\'{e}chelle, le m\^{e}me petit insecte pouvant devenir un
pr\'{e}dateur monstrueux et autrement redoutable, comme il est arriv\'{e} au
(et l'on s'est tous rang\'{e} du c\^{o}t\'{e} du) minuscule M. Carey (Grant
Williams) lors de son combat de gladiateur contre une araign\'{e}e (!), dans
le tr\`{e}s philosophique \textit{L'Homme qui r\'{e}tr\'{e}cit}, de Jack
Arnold $(1957).$ Disons donc que tout \^{e}tre vivant est par essence pr\'{e}%
dateur, ne serait-ce qu'envers l'oxyg\`{e}ne ou la lumi\`{e}re du soleil, et
comme la notion de plaisir et de douleur ne pourrait \^{e}tre dissoci\'{e}e
du concept de conscience, ou du moins celui de sentience, compl\'{e}tons par
ce passage de Lotka o\`{u} il va m\^{e}me jusqu'\`{a} mettre en doute
l'inconscience pr\'{e}sum\'{e}e des objets inertes : \textit{The inference
that [at least a certain form of] consciousness is absent in non-living
matter reminds one somewhat of the assumption commonly made by ignorant
persons that insects or similar voiceless creatures feel no pain (...) The
truth is, all we can state with any degree of confidence is that, if
non-living matter possesses any kind of consciousness, this must be of a
character so radically different from our own as wholly to transcend our
powers of imagination.} Ajoutons aussi, pour clore empathiquement ce
paragraphe, un vers bien connu (mais difficilement traduisible) d'al-Ma`arr%
\={\i}, v\'{e}g\'{e}tarien et antisp\'{e}ciste tr\`{e}s en avance sur son
temps, allant jusqu'\`{a} \'{e}lever la main qui lib\`{e}re
compassionnellement une puce sur la main g\'{e}n\'{e}reusement charitable !

\section{Le pr\'{e}dateur et la proie au Paradis\newline
\textit{(Le r\'{e}cit du lion)}}

\noindent \textit{Ibn al-Q\={a}reh' fait la rencontre d'un lion au Paradis,
en train de d\'{e}vorer tout un troupeau de bovins avec leurs petits, n'en 
\'{e}tant rassasi\'{e} ni de cent ni de deux cents t\^{e}tes. Il se dit
alors : \textquotedblleft le lion, tel qu'on l'a connu, quand il d\'{e}%
vorait la maigre brebis, en restait plusieurs jours \`{a} jeun.%
\textquotedblright\ Le lion se trouve alors inspir\'{e} \`{a} parler (et il
a su ce qu'Ibn al-Q\={a}reh' se disait) : \textquotedblleft \^{O} cr\'{e}%
ature de Dieu ! Ne vous sert-on pas au Paradis le plat fastueux pour en
manger autant que l'\^{a}ge des Cieux et de la Terre, vous en r\'{e}galant,
n'en \'{e}tant point rassasi\'{e}, et le plat nullement finissable ? C'est
pareil pour moi, je d\'{e}vore ce que je veux avec la bonne volont\'{e} de
Dieu{\tiny \ }; ni ongle ni canine ne ferait de mal \`{a} la proie
[traduction litt\'{e}rale, \texttt{far\={\i}ssa}'\ en arabe], qui \'{e}%
prouve le m\^{e}me plaisir que le mien, avec la bienveillance de son Dieu Le
Tout-Puissant !\textquotedblright\ Le lion lui explique ensuite son histoire
avec `Otba Ibn Ab\={\i} Lah'ab quand il \'{e}tait en route vers l'\'{E}%
gypte, acte qui lui a valu son ticket pour le Paradis...}

\section{De la validit\'{e} du mod\`{e}le de Lotka-Volterra : Gause sur les
pas de van der Pol}

\noindent Il semble que s'il est un des tout premiers travaux (pour ne pas
dire le premier) qui soit digne d'int\'{e}r\^{e}t concernant la validit\'{e}
du mod\`{e}le de Lotka-Volterra (et des conclusions qui en d\'{e}coulent),
ce serait bien l'\OE uvre de Georgi\u{\i} Gause sus-cit\'{e}e. Comme le
souligne l'auteur dans sa pr\'{e}face, \textit{les donn\'{e}es exp\'{e}%
rimentales qui pourraient servir de base \`{a} la compr\'{e}hension des
processus de la lutte pour la vie manquent presque totalement}. Et
d'ajouter, \`{a} propos des observations faites \textit{in situ} et sur
lesquelles se sont appuy\'{e}s Lotka et Volterra : \textit{Quelle qu'en soit
l'inspiration g\'{e}niale, la consid\'{e}ration de telles donn\'{e}es ne
peut aboutir qu'\`{a} des conjectures. La solution d'un probl\`{e}me si
essentiellement dynamique doit \^{e}tre appuy\'{e}e sur des preuves exp\'{e}%
rimentales}. Mais avant de venir \`{a} la conclusion pour le moins
surprenante qui d\'{e}coule des exp\'{e}riences in vitro men\'{e}es par
Gause, notons encore cette nuance dans la pr\'{e}face, et qui t\'{e}moigne
d'un certain reflexe qualitatif chez le Biologiste : \textit{Si nous nous
rappelons qu'\`{a} cause de la complexit\'{e} de ces \'{e}quations les math%
\'{e}maticiens ne peuvent pas pour la plupart d'entre elles nous indiquer
rien d'autre que des propri\'{e}t\'{e}s qualitatives, nous aussi, pour le
moment, n'exigerons rien de plus des exp\'{e}riences biologiques. Nous
voudrions souligner seulement que nous nous efforcerons d'\'{e}tablir
d'abord dans tous les cas le type [en italique dans le texte] des
changements d'une association d\'{e}termin\'{e}e par voie d'exp\'{e}%
rimentation qualitative [en italique], et seulement ensuite de rattacher ce
type \`{a} toutes les d\'{e}pendances quantitatives d\'{e}licates existant
dans l'association}. Comment ne pas reconnaitre ici l'esprit d'Henri Poincar%
\'{e}, dont l'auteur n'h\'{e}site pas \`{a} utiliser l'une des premi\`{e}res
m\'{e}thodes, \`{a} savoir la lin\'{e}arisation au voisinage d'un \'{e}%
quilibre, pour d\'{e}duire d\`{e}s les premi\`{e}res pages des r\'{e}sultats
qualitatifs quant \`{a} l'extinction des populations dans une association
faisant interagir \textit{deux esp\`{e}ces de \textquotedblleft
niche\textquotedblright\ identique se disputant la m\^{e}me nourriture}.
D'ailleurs, \`{a} l'instar de van der Pol, l'auteur excelle dans
l'utilisation de la m\'{e}thode des isoclines, n'h\'{e}sitant pas \`{a}
qualifier certaines intersections de n\oe uds, le tout pr\'{e}sent\'{e}
(traduit ?) dans un fran\c{c}ais irr\'{e}prochable, si ce n'est ce curieux
\textquotedblleft point singuli\`{e}re\textquotedblright\ qui revient fr\'{e}%
quemment dans les illustrations\ldots\ 

\vspace*{0.2cm}

\noindent Pour que ce paragraphe (et cette note de mani\`{e}re g\'{e}n\'{e}%
rale) ne se transforme pas en un survey de l'\OE uvre de Gause (et en un
survey, tout court), ce qui n'est nullement le but, on se contentera d'en
fournir la principale conclusion, tout en invitant le lecteur \`{a} (re)d%
\'{e}couvrir cette \OE uvre math\'{e}matico-exp\'{e}rimentale qui s'inscrit
dans la pure lign\'{e}e des trait\'{e}s fondateurs de Lotka et Volterra.
Mais d'abord, notons un fait pour le moins surprenant, c'est que l'\OE uvre
de Gause ne peut \^{e}tre dissoci\'{e}e de l'\OE uvre de van der Pol, comme
on peut le constater d\`{e}s le premier chapitre traitant du mod\`{e}le comp%
\'{e}titif \'{e}voqu\'{e} ci-dessus : \textit{Nous voudrions signaler ici
une analogie int\'{e}ressante. Apparemment, le syst\`{e}me des \'{e}quations
(1) [le mod\`{e}le comp\'{e}titif] caract\'{e}rise non seulement l'expulsion
d'une esp\`{e}ce par une autre de l'association biologique, mais il est
commun \`{a} toute une s\'{e}rie de domaines des sciences naturelles. Il repr%
\'{e}sente l'\'{e}quation diff\'{e}rentielle de l'action r\'{e}ciproque de
deux processus qui se font concurrence. Comme l'\'{e}crit van der PoL (1934)
: \textquotedblleft En effet, il a \'{e}t\'{e} montr\'{e} qu'une oscillation 
\'{e}lectrique supprime l'autre. Il est int\'{e}ressant de noter que nos 
\'{e}quations pour ce processus qui furent d'abord d\'{e}riv\'{e}es en 1921,
sont exactement \'{e}gales \`{a} celles qui se rencontrent dans le probl\`{e}%
me maintenant c\'{e}l\`{e}bre de la bioc\'{e}nologie (Lotka, Volterra). Du
point de vue math\'{e}matique, l'expulsion d'une esp\`{e}ce par une autre
est analogue au probl\`{e}me que nous avons consid\'{e}r\'{e}, o\`{u} une
oscillation, tandis qu'elle se forme, supprime l'autre. Pourtant ici cette
analogie ne sera pas pouss\'{e}e plus loin.\textquotedblright }\ Par
ailleurs, la disparition des fluctuations p\'{e}riodiques r\'{e}guli\`{e}res
-- \`{a} la Lotka-Volterra -- au profit de fluctuations de relaxation -- 
\`{a} la van der Pol -- est mise en exergue d\`{e}s le d\'{e}but du troisi%
\`{e}me chapitre, traitant de deux esp\`{e}ces dont l'une se nourrit de
l'autre : \textit{Les mat\'{e}riaux d'exp\'{e}rimentation, accumul\'{e}s ces
temps derniers, montrent que les pr\'{e}misses de l'\'{e}quation (1) [le mod%
\`{e}le de Lotka-Volterra] ne se trouvent \^{e}tre justes que pour les syst%
\`{e}mes biologiques tr\`{e}s primitifs, et qu'au cours de l'\'{e}volution
il se forme chez les organismes toute une s\'{e}rie d'adaptations
biologiques qui changent radicalement la nature des fluctuations p\'{e}%
riodiques de la population mixte}. Ainsi, adoptant la m\'{e}thode d\'{e}%
ductive dont se servaient les physiciens, le probl\`{e}me principal de l'\OE %
uvre de Gause s'\'{e}nonce comme suit : \textit{Comment les adaptations
biologiques, qui se forment dans le processus de l'\'{e}volution,
agissent-elles sur les propri\'{e}t\'{e}s qualitatives [en italique dans le
texte] des fluctuations biologiques ? }La r\'{e}ponse tient dans un petit
bocal de verre d'\`{a} peine 1 cm de diam\`{e}tre et 2.5 cm de hauteur, o%
\`{u} des acariens luttent pour la vie dans 0.2 g de farine ! C'est un peu
le Yellowstone National Park r\'{e}duit \`{a} l'\'{e}chelle microscopique,
le Cheyletuseruditus jouant le r\^{o}le du lynx et l'Aleuroglyphusagilis
celui du li\`{e}vre de neige ! D'o\`{u} le verdict :

\vspace*{0.2cm}

\noindent\textit{Les fluctuations classiques ininterrompues de la population
pr\'{e}suppos\'{e}es par Lotka-Volterra peuvent \^{e}tre observ\'{e}es dans
des associations biologiques tr\`{e}s primitives o\`{u} l'intensit\'{e} de
l'attaque des agresseurs contre les victimes n'est pas grande et o\`{u} elle
est soumise aux lois du hasard. Au cours de l'\'{e}volution du syst\`{e}me
biologique il se forme des adaptations vari\'{e}es qui augmentent l'intensit%
\'{e} d'attaque des victimes par les agresseurs. En fin de compte, les
fluctuations classiques se conservent seulement dans la zone pr\`{e}s de
l'origine des coordonn\'{e}es, o\`{u} l'intensit\'{e} d'attaque est
affaiblie. Ult\'{e}rieurement elles disparaissent et l'agresseur peut, ou
bien ne pas s'acclimater, ou s'il s'acclimate d\'{e}truire les victimes
jusqu'\`{a} la fin, et ensuite il s'\'{e}teint lui-m\^{e}me. De cette fa\c{c}%
on il se cr\'{e}e un type tout \`{a} fait nouveau de fluctuations dans les
associations biologiques, ce que les physiciens nomment des oscillations de
relaxation (\ldots ) Ainsi que le remarque van der PoL (1934), ce qui est
caract\'{e}ristique pour les oscillations de relaxation c'est le fait que
pendant la partie la plus grande de la p\'{e}riode le ph\'{e}nom\`{e}ne a
une conduite typique ap\'{e}riodique ou asymptotique (population pure de
victimes) et, apr\`{e}s cela, le syst\`{e}me devient soudain instable (les
agresseurs ou l'infection bact\'{e}rienne peuvent s'acclimater), et le d\'{e}%
sordre passe d'une mani\`{e}re discontinue \`{a} une autre valeur et ensuite
le m\^{e}me ph\'{e}nom\`{e}ne de d\'{e}charge se r\'{e}p\`{e}te de nouveau,
etc., de sorte qu'une oscillation de relaxation a le caract\`{e}re d'un ph%
\'{e}nom\`{e}ne de d\'{e}charge qui toujours se r\'{e}p\`{e}te. La p\'{e}%
riode de temps est donn\'{e}e par un temps de relaxation, d'o\`{u} le nom du
ph\'{e}nom\`{e}ne}.

\vspace*{0.2cm}

\noindent Et de conclure :

\noindent\textit{Tel est par cons\'{e}quent le tableau de l'\'{e}volution
des associations biologiques : l'augmentation de l'adaptabilit\'{e} des
agresseurs tend \`{a} transformer les associations en associations de
relaxation, et la m\^{e}me augmentation d'adaptabilit\'{e} des victimes \`{a}
les ramener de nouveau aux associations \`{a} fluctuations classiques}.

\vspace*{0.2cm}

\noindent Le mod\`{e}le de Lotka-Volterra serait donc une sorte d'antipode\
du mod\`{e}le de van der Pol, le mod\`{e}le r\'{e}el de la lutte pour la vie
-- beaucoup plus complexe -- \'{e}tant une \'{e}volution qui
\textquotedblleft oscillerait\textquotedblright\ ind\'{e}finiment entre ces
deux configurations. Int\'{e}ressant !

\section{De la cyclicit\'{e} de la vie :\newline
\textit{In Bed}, de Rare Earth (Get Ready, 1969)}

\noindent{\small Tom Baird, Wesley \& Lynn Henderson, d'apr\`{e}s le
quatrain \textit{\`{A} son lit} d'Isaac de Benserade, traduit en anglais par
Samuel Johnson. Chanteur principal: Pete Rivera. Ch\oe urs: Rod Richards
(Guitare), Kenny James (Orgue Hammond B-3 / Piano \'{e}lectrique), John
Persh (Basse), Gil Bridges (Saxophone / Fl\^{u}te)}

\bigskip

\textit{In bed we laugh, in bed we cry}

\textit{And born in bed, in bed we'll die}

\textit{As life goes on and time goes by}

\textit{We're born in bed, in bed we'll die}

\bigskip

\textit{Woman becomes the tree of life}

\textit{A cycle once more to begin}

\textit{Through wisdom gained in ages past}

\textit{She is the start and the end}

\textit{(\ldots )}

\bigskip

\textit{In innocence a child is born}

\textit{A being with no past}

\textit{Yet in his eyes a fear takes shape}

\textit{A fear a fear will last}

\textit{(\ldots )}

\bigskip

\textit{Can fear of death be fear of life?}

\textit{A fear of living life alone}

\textit{When love is found the fear is past}

\textit{And her life becomes known}

\textit{(\ldots )}

\section{Le mod\`{e}le herbivore de Lotka\newline
et le mod\`{e}le carnivore de Volterra}

\noindent Revenons-en aux faits. Ce qu'on d\'{e}nomme aujourd'hui le mod\`{e}%
le de Lotka-Volterra apparait dans l'\OE uvre d'Alfred Lotka exactement page 
$88,$ \`{a} ceci pr\`{e}s que les coefficients associ\'{e}s aux termes non
lin\'{e}aires sont a priori des fonctions de l'effectif des deux
populations. Il s'agit du chapitre VIII traitant des \'{e}quations
fondamentales de la cin\'{e}tique, avec les cas sp\'{e}ciaux de deux et
trois variables d\'{e}pendantes. Dans le cadre fondamental o\`{u} une esp%
\`{e}ce $S_{1}$ sert de nourriture pour une autre esp\`{e}ce $S_{2},$
l'auteur y distingue quatre types d'interd\'{e}pendance :

\vspace*{0.2cm}

\noindent a) \ L'organisme $S_{2}$ tue sur le coup $S_{1}$ dans le processus
de pr\'{e}dation. L'auteur use cependant du terme anglais \textquotedblleft
episite\textquotedblright\ (\'{e}tymologiquement, du grec epi
(\textquotedblleft upon\textquotedblright ) et sitos (\textquotedblleft
food\textquotedblright )), plut\^{o}t que celui de \textquotedblleft
predator.\textquotedblright

\vspace*{0.2cm}

\noindent b) \ $S_{2}$ vit aux d\'{e}pens de $S_{1},$ ne le tuant pas
directement. $S_{2}$ est le parasite et $S_{1}$ l'h\^{o}te, l'\'{e}pid\'{e}%
miologie quantitative apparaissant ainsi comme une branche sp\'{e}ciale du
sujet g\'{e}n\'{e}ral qui nous occupe ici, fait remarquer l'auteur.

\vspace*{0.2cm}

\noindent c) \ $S_{2}$ se nourrit des cadavres de (ou des d\'{e}chets
produits par) $S_{1},$ dont la mort est due \`{a} d'autres causes. L'auteur
use du terme anglais \textquotedblleft saprophagous\textquotedblright\ (ou
\textquotedblleft saprophytic\textquotedblright ), qui veut dire charognard
en fran\c{c}ais. L'auteur fait remarquer que, contrairement aux types
d'interaction (a) et (b), le type (c) est plut\^{o}t b\'{e}n\'{e}fique pour
la population h\^{o}te, puisque $S_{1}$ joue le r\^{o}le de nettoyeur
(scavenger). En quelque sorte, ce sont les \'{e}boueurs de la nature !

\vspace*{0.2cm}

\noindent d) \ $S_{2}$ et $S_{1}$ vivent en symbiose, ce qui est \`{a} un
certain degr\'{e} b\'{e}n\'{e}fique pour les deux esp\`{e}ces. L'auteur
donne un exemple \'{e}vident, celui de l'Homme et ses animaux domestiques
ainsi que les plantes cultiv\'{e}es. On serait bien tent\'{e} de rajouter le
mod\`{e}le paradisiaque d'al-Ma`arr\={\i} o\`{u} la proie s'offre volontiers
au pr\'{e}dateur, \'{e}prouvant le m\^{e}me plaisir que celui-ci en se
faisant d\'{e}vorer, contrairement \`{a} l'animal domestique (ou la plante,
si l'on admet qu'elle soit dot\'{e}e d'une certaine forme de conscience)
dont l'abattage (la pr\'{e}dation de type (a)) n'est que retard\'{e}, mais
minutieusement planifi\'{e}, \textit{\textquotedblleft \`{a} l'insu de [son]
plein gr\'{e}\textquotedblright\ !}

\vspace*{0.2cm}

\noindent L'auteur se livre ensuite \`{a} une discussion qualitative quant 
\`{a} la possibilit\'{e} d'un mode oscillatoire pour approcher l'\'{e}%
quilibre, et ce en fonction des valeurs propres de la lin\'{e}arisation au
voisinage de cet \'{e}quilibre. Sans en faire une \'{e}valuation au sens
propre du terme, le raisonnement est correct, si ce n'est ce petit passage d%
\'{e}j\`{a} \'{e}voqu\'{e} auparavant, o\`{u} un mode oscillatoire est
totalement exclu dans le cas d'une configuration de deux valeurs propres r%
\'{e}elles (on sait en fait qu'une perturbation non lin\'{e}aire strictement 
$C^{1}$ d'un n\oe ud peut tr\`{e}s bien transformer celui-ci en un foyer,
mais curieusement, l'inverse n'est jamais envisageable). \`{A} moins qu'une
partie lin\'{e}aire suivie de trois points de suspension veuille
implicitement dire que le champ est de classe $C^{\infty }...$

\vspace*{0.2cm}

\noindent L'auteur enchaine ensuite avec un exemple concret, en lien avec le
type (b) d'interaction, celui du mod\`{e}le \'{e}pid\'{e}miologique d'Erich
Martini $(1921)$ concernant la lutte contre le paludisme\footnote{%
E. Martini,\textit{\ Berechnungen und Beobachtungen zur Epidemiologie und Bek%
\"{a}mpfung der Malaria auf Grund von Balkanerfahrungen}, Hamburg (Gente)
1921.}. Math\'{e}matiquement, le mod\`{e}le de Martini est de type
Lotka-Volterra, \`{a} ceci pr\`{e}s que la partie lin\'{e}aire n'est pas
diagonale, mais triangulaire inf\'{e}rieure. Une analyse de la stabilit\'{e}
des deux \'{e}quilibres en fonction de la disposition des valeurs propres, 
\'{e}tude d\'{e}j\`{a} men\'{e}e par Lotka\footnote{%
A. J. Lotka, \textit{Contribution to the analysis of malaria epidemiology},
The American Journal of Hygiene, 3: 1--121, 1923.} en $1923,$ est ensuite
rappel\'{e}e en mettant l'accent sur la possibilit\'{e} d'un mode d'approche
oscillatoire, traduisant l'occurrence potentielle d'une s\'{e}rie de vagues 
\'{e}pid\'{e}miques. Fait marquant, c'est qu'une solution compl\`{e}te du mod%
\`{e}le a \'{e}t\'{e} fournie par le math\'{e}maticien britannique George
Neville Watson\footnote{%
G. N. Watson,\textit{\ Martini's Equations for the Epidemiology of
Immunising Diseases}, Nature, vol. 111, 1923, p. 808.} (\`{a} ne pas
confondre avec son homologue Henry William Watson, dont le nom est associ%
\'{e} aux mod\`{e}les \'{e}pid\'{e}miologiques via le processus de Bienaim%
\'{e}-Galton-Watson), dans le cas o\`{u} le taux par unit\'{e} de temps de
la population parmi la population infect\'{e}e qui a cess\'{e} d'\^{e}tre
consid\'{e}r\'{e}e en tant que telle, que ce soit apr\`{e}s gu\'{e}rison ou
apr\`{e}s disparition, ce taux donc, co\"{\i}ncide avec celui de la
population \textquotedblleft non disponible\textquotedblright\ apr\`{e}s
perte d'immunit\'{e} ou disparition. Un second exemple est pr\'{e}sent\'{e},
toujours dans le cadre de la pr\'{e}vention contre le paludisme, celui du mod%
\`{e}le de Sir Ronald Ross\footnote{%
R. Ross, \textit{The Prevention of Malaria}, Second Edition, 1911, p. 679.},
Nobel de m\'{e}decine dont les travaux pionniers ont servi de base pour la th%
\'{e}orie -- maintenant centenaire -- de Kermack-McKendrick. Math\'{e}%
matiquement similaire \`{a} celui de Martini, mais datant de $1911,$ et
ayant lui aussi \'{e}t\'{e} largement trait\'{e} par Lotka en $1923,$
l'auteur se contente de mettre en exergue et de discuter la fameuse courbe
en $S,$ caract\'{e}ristique de la propagation d'une \'{e}pid\'{e}mie
parasitaire au sein de la population.

\vspace*{0.2cm}

\noindent Le troisi\`{e}me exemple est crucial. Il fait r\'{e}f\'{e}rence
aux travaux de l'entomologiste canadien William Robin Thompson, publi\'{e}s
en $1922$ dans les Comptes Rendus de l'Acad\'{e}mie des Sciences\footnote{%
W. R. Thompson, \textit{Th\'{e}orie de l'action des parasites entomophages},
C. R. Acad. Sci. Paris 174, 1201-1204, 1433-1435, 1647-1649, 175, 65-68.
1922. Voir aussi R. A. Wardle and P. Buckle, \textit{The Principles of
Insect Control}, Longmans, Green \& Co., 1924.}, et o\`{u} l'on d\'{e}%
veloppe une formule du taux de la population attaqu\'{e}e par les parasites
pour une g\'{e}n\'{e}ration donn\'{e}e : c'est \textit{la loi de croissance
simple autocatacin\'{e}tique}. Et c'est \`{a} ce moment pr\'{e}cis, apr\`{e}%
s avoir montr\'{e} les limites inh\'{e}rentes \`{a} cette formule, notamment
en ce qui concerne l'utilisation du vague concept de g\'{e}n\'{e}ration
comme unit\'{e} de temps, ainsi que la non moins floue notion de taux de
multiplication par g\'{e}n\'{e}ration des deux esp\`{e}ces, que Lotka
introduit ce qu'on d\'{e}nomme aujourd'hui le mod\`{e}le de Lotka-Volterra,
et ce comme une relecture dynamique -- en temps r\'{e}el -- du probl\`{e}me
expos\'{e} par Thompson : \textit{In view of the doubtful features in
Thompson's formula which have been indicated above, it appears desirable to
attack his problem in quantitative parasitology from another angle. We may
do this by following the general method which has here been set forth and
exemplified}. Et avec une simplicit\'{e} d\'{e}sarmante, apr\`{e}s un petit
paragraphe ponctu\'{e} \`{a} deux reprises par un \textquotedblleft is
evidently\textquotedblright\ (on l'aura devin\'{e}, cela concernait la
justification dans le mod\`{e}le des deux termes non lin\'{e}aires), que
l'auteur introduit les deux fameuses \'{e}quations, apr\`{e}s un troisi\`{e}%
me \textquotedblleft we have evidently\textquotedblright , \'{e}quations
reproduites ci-apr\`{e}s avec la disposition et les notations d'origine :%
\begin{equation}
\left. 
\begin{array}{c}
\dfrac{dN_{1}}{dt}=r_{1}N_{1}-kN_{1}N_{2} \\ 
\dfrac{dN_{2}}{dt}=KN_{1}N_{2}-d_{2}N_{2}%
\end{array}%
\right\}  \tag{27}
\end{equation}%
On notera au passage l'accolade fermante \`{a} droite, logique de d\'{e}%
duction oblige(ait), le choix entre accolade ouvrante ou fermante pouvant
presque s'apparenter au d\'{e}bat technique concernant la conduite \`{a}
gauche ou \`{a} droite !

\vspace*{0.2cm}

\noindent Ensuite, apr\`{e}s d\'{e}veloppement en s\'{e}rie en $N_{1}$ et $%
N_{2}$ de la fonction $k,$ l'auteur se contente dans un premier lieu d'une
approximation du mod\`{e}le, obtenant ce qu'on d\'{e}nomme r\'{e}ellement
aujourd'hui le mod\`{e}le de Lotka-Volterra. Il ne tarde pas \`{a} remarquer
l'absence du terme lin\'{e}aire en $N_{2}$ (resp. $N_{1})$ dans la premi\`{e}%
re (resp. deuxi\`{e}me) \'{e}quation, anticipant ce qu'on qualifie
aujourd'hui de cas non hyperbolique concernant l'\'{e}tude au voisinage de l'%
\'{e}quilibre de la coexistence : \textit{It will be observed that the
\textquotedblleft diagonal\textquotedblright\ terms in the linear part of} $%
(27),(29)$ \textit{[system obtained after expansion of }$k$ \textit{as power
series in }$N_{1}$ \textit{and }$N_{2}$\textit{] are lacking, i.e., there is
no linear term containing} $N_{2}$ \textit{in the first equation of} $(27)$ 
\textit{and none containing} $N_{1}$ \textit{in the second. This gives rise
to an exceptional case to which the general solution given in Chapter VI is
not applicable}.

\vspace*{0.2cm}

\noindent On connait la suite, division de $dN_{1}/dt$ par $dN_{2}/dt,$ int%
\'{e}gration, d\'{e}placement de l'\'{e}quilibre, obtention de la fameuse int%
\'{e}grale premi\`{e}re, puis trac\'{e} num\'{e}rique du cours des \'{e}v%
\'{e}nements : \textit{By giving successively different values to the
arbitrary constant [of integration] }$M$\textit{\ a family of closed curves
is obtained for the plot of [the integral, expanded by Taylor's theorem]} $%
(34)$ \textit{in rectangular coordinates, as indicated in figure }$13$ 
\textit{[below].}

\bigskip

\noindent Trac\'{e} num\'{e}rique, mais qu'entendait-on d\'{e}j\`{a} par ce
terme un si\`{e}cle auparavant ? On pourrait bien imaginer M. Lotka, table
de logarithmes \`{a} la main, reporter des valeurs bien cibl\'{e}es sur
papier millim\'{e}tr\'{e}, puis proc\'{e}der \`{a} plusieurs tentatives de
lissage pour imiter l'ovo\"{\i}de en se servant d'un pistolet en bois ! Si
la courbe de niveau \'{e}tait une signature manuscrite, on dirait bien Tom
Ripley (Alain Delon) essayant d'usurper l'identit\'{e} de Philippe Greenleaf
(Maurice Ronet) dans Plein Soleil !

\vspace*{0.2cm}

\noindent L'auteur se r\'{e}conforte ensuite en notant que ce comportement
cyclique co\"{\i}ncide avec les observations d\'{e}j\`{a} formul\'{e}es \`{a}
la fin du XIXe si\`{e}cle par Leland Ossian Howard, Chef du Bureau of
Entomology de l'US Department of Agriculture, mais ne manque pas de noter
que les conclusions faites par Thompson ne pr\'{e}voyaient pas un tel
comportement. Justement, c'est cette pr\'{e}sum\'{e}e extinction \`{a} long
terme de l'h\^{o}te et du parasite, pr\'{e}vue par Thompson, qui am\`{e}nera
Lotka \`{a} consid\'{e}rer cette possibilit\'{e} au paragraphe suivant. Mais
d'abord, rigueur oblige, il ne manque pas de revenir sur son mod\`{e}le
simplifi\'{e} apr\`{e}s approximation, et de noter \`{a} propos des termes
de degr\'{e}s sup\'{e}rieurs en $N_{1}$ et $N_{2}$ qui ont \'{e}t\'{e} n\'{e}%
glig\'{e}s: \textit{When they are taken into account it is found that, in
general, the system of closed curves in figure} $13$ \textit{is replaced by
a spiral winding about the second equilibrium point (see fig.} $14$ \textit{%
[right at the bottom]).} \textit{The process is still oscillatory, but, in
general, it is the nature of a damped oscillation. For detail of this more
exact treatment the reader must be referred to the original literature}.

\begin{center}
\includegraphics[scale=1]{Lotka1.png}

{\small Quelques trac\'{e}s du portrait de phase du mod\`{e}le de
Lotka-Volterra [3, pp. 90-91].}

\bigskip
\end{center}

\noindent L'auteur r\'{e}f\`{e}re ensuite, pour une fois, \`{a} l'\OE uvre
de Poincar\'{e} (et aussi au Trait\'{e} d'Analyse de Picard), sans pour
autant qualifier l'\'{e}quilibre de foyer, comme l'aurait fait Poincar\'{e}.
D'ailleurs, il serait int\'{e}ressant d'imaginer \`{a} travers un article
fictif comment le p\`{e}re fondateur de la th\'{e}orie qualitative des \'{e}%
quations diff\'{e}rentielles aurait trait\'{e} le mod\`{e}le de
Lotka-Volterra ! Sans avoir la moindre pr\'{e}tention de se mettre dans la
peau de Poincar\'{e}, mais vu son style d\'{e}monstratif reconnaissable
entre mille, on s'accorderait bien \`{a} dire qu'\`{a} propos de l'\'{e}%
quilibre de la coexistence, le r\'{e}sultat ne m\'{e}ritant peut-\^{e}tre
pas le statut de th\'{e}or\`{e}me, le scientifique universaliste se
contenterait de l'\'{e}noncer ainsi : \guillemotleft\ Je dis que ce point
singulier est un centre \guillemotright , suivi d'un \guillemotleft\ En
effet... \guillemotright , pour finir avec son fameux \guillemotleft\ %
C.Q.F.D. \guillemotright\ Mais comprendre ici, Ce Qui Fait D\'{e}bat !

\vspace*{0.2cm}

\noindent Par suite, c'est en \'{e}voquant la question d'une possible
extermination d'une esp\`{e}ce par l'autre (entrainant par suite la
disparition de celle-ci), que Lotka revient sur un travail ant\'{e}rieur,
qu'il ne nomme pas, mais dont on comprend ais\'{e}ment qu'il s'agit de sa
note analytique concernant certaines relations rythmiques dans les syst\`{e}%
mes organiques, publi\'{e}e en 1920 dans les Proceedings of the National
Academy of Sciences\footnote{%
A. J. Lotka, \textit{Analytical Note on Certain Rhythmic Relations in
Organic Systems}, Proc. Natl. Acad. Sci. U.S.A. 6 (7): 410--415, 1920.}. Et
c'est \`{a} travers cette note que l'on se rend compte que l'un des tout
premiers exemples vivants de mod\`{e}les proie-pr\'{e}dateur\ -- si ce n'est
le premier -- \`{a} \^{e}tre consid\'{e}r\'{e} par Lotka dans le cadre g\'{e}%
n\'{e}ral des syst\`{e}mes d'\'{e}quations diff\'{e}rentielles ordinaires
est bel et bien un mod\`{e}le o\`{u} la proie est une plante, \textit{%
deriving its nourishment from a source presented in such large excess that
the mass of the source may be considered constant during the period of time
with which we are concerned}, le pr\'{e}dateur \'{e}tant un animal
herbivore. Le contraste avec le sch\'{e}ma classique li\`{e}vre/loup laisse
entendre que non pas seulement l'animal herbivore peut \^{e}tre consid\'{e}r%
\'{e} comme pr\'{e}dateur, mais l'herbe aussi, et \`{a} bien des \'{e}gards.
En d'autres termes, tant qu'on n'a pas encore perc\'{e} les myst\`{e}res de
la conscience, on ne peut \textquotedblleft snober\textquotedblright\ un 
\^{e}tre vivant, aussi docile soit-il -- et encore faut-il que ce terme ait
un quelconque sens dans l'univers impitoyable de la lutte pour la vie, et ce
en lui \^{o}tant le statut, certes peu flatteur, de pr\'{e}dateur !

\vspace*{0.2cm}

\noindent Enfin, Quand Lotka nomme son paragraphe concernant l'introduction
d'une troisi\`{e}me esp\`{e}ce, on s'attendait naturellement \`{a} un
traitement d'une chaine alimentaire \`{a} trois niveaux : proie, pr\'{e}%
dateur et super-pr\'{e}dateur. On sait que l'\'{e}tude des principaux modes
de comportement d'un tel syst\`{e}me ne peut \^{e}tre men\'{e}e \`{a} bien
qu'en mobilisant des outils tr\`{e}s sophistiqu\'{e}s en th\'{e}orie des
bifurcations. Pour une proie \`{a} croissance logistique et une (super-)pr%
\'{e}dation de type Holling II, le r\'{e}sultat est que, en plus des \'{e}%
quilibres de coexistence stationnaire ou cyclique, le syst\`{e}me peut
exhiber un comportement chaotique \'{e}manant d'une bifurcation de Hopf
ainsi que d'une bifurcation homoclinique d\'{e}g\'{e}n\'{e}r\'{e}e dans le
sous-syst\`{e}me proie-pr\'{e}dateur. Finalement, on se rend compte qu'en
fait, la troisi\`{e}me esp\`{e}ce introduite par Lotka n'\'{e}tait autre
qu'un second type de proie pour le pr\'{e}dateur. En d'autres termes, c'est
comme si le pr\'{e}dateur avait chang\'{e} de restaurant et se verrait cette
fois-ci s'offrir une carte de menu avec plus de choix ! La conclusion est n%
\'{e}anmoins contre-intuitive : alors que la nouvelle situation \'{e}tait
naturellement cens\'{e}e r\'{e}duire l'ampleur de la voracit\'{e} du pr\'{e}%
dateur envers la proie, dans certaines circonstances, l'introduction de
cette source additionnelle de nourriture pourrait causer l'extermination m%
\^{e}me de la source de base ! La transposition de ce fait dans le domaine
de la p\^{e}che n'en est pas moins int\'{e}ressante : \textit{It has been
pointed out that in sea fisheries the accompanying presence of a common fish
may cause the extermination of a rarer species which, were it present alone,
would be protected by its very scarcity, since this would make fishing
unprofitable. But the more abundant fish continues to render a balance of
profit from the trawling operations, and thus the rarer species, so long as
any of it remains, is gathered in with the same net that is cast primarily
for common species}.

\vspace*{0.2cm}

\noindent Qu'aurait-il dit, D'Ancona ? Et \`{a} propos, quel \'{e}tait
justement le mode d'approche de Volterra de ce qu'on d\'{e}nomme aujourd'hui
le mod\`{e}le de Lotka-Volterra ?

\vspace*{0.2cm}

\noindent Dans l'\OE uvre de Volterra, le mod\`{e}le fait l'objet du deuxi%
\`{e}me paragraphe de la premi\`{e}re partie, intitul\'{e}, traduction litt%
\'{e}rale, \textit{(Association biologique de) deux esp\`{e}ces dont l'une
se nourrit de l'autre}, et par esp\`{e}ce, entendre esp\`{e}ce animale. Le
syst\`{e}me est pr\'{e}sent\'{e} page $22$ comme suit :%
\begin{equation*}
(A_{1})\ \ \ \ \frac{dN_{1}}{dt}=\left( \varepsilon _{1}-\gamma
_{1}N_{2}\right) N_{1}\ \ \ \ \ \ \ \ (A_{2})\ \ \ \ \frac{dN_{2}}{dt}%
=\left( -\varepsilon _{2}+\gamma _{2}N_{1}\right) N_{2}
\end{equation*}%
L\`{a} o\`{u} Lotka en fait une analyse en \`{a} peine une page pour obtenir
le portrait de phase, Volterra, rigueur de math\'{e}maticien physicien
oblige, s'y \'{e}tend sur plusieurs pages. En totalit\'{e}, il consacre non
moins de vingt-six pages pour le traitement complet du mod\`{e}le, certains
dessins servant de base pour la construction de son \textquotedblleft
diagramme des fluctuations\textquotedblright\ (figures ci-bas) \'{e}tant
dignes d'un croquis du Codex Atlanticus de L\'{e}onard de Vinci ! Et les
trois lois qui sous-tendent les courbes solutions, en l'occurrence la loi du
cycle p\'{e}riodique, celle de la conservation des moyennes ou encore celle
de leur perturbation, rappellent curieusement leurs homologues k\'{e}pl\'{e}%
riennes ! L'auteur n'\'{e}voque pas cette analogie, mais semble laisser le
lecteur par lui-m\^{e}me \'{e}prouver cette impression de d\'{e}j\`{a}-vu.
Et c'est justement la troisi\`{e}me loi plaidant en faveur de la proie, sous
certaines conditions bien entendu, puisque l'auteur en montre les limites au
cinqui\`{e}me paragraphe, qui pourrait \^{e}tre consid\'{e}r\'{e}e comme la r%
\'{e}ponse \`{a} la question de D'Ancona. L'auteur ne manque pas aussi de
rappeler que Charles Darwin avait d\'{e}j\`{a} une certaine intuition du ph%
\'{e}nom\`{e}ne en lien avec la loi de la perturbation des moyennes,
lorsqu'il \'{e}crit dans son \OE uvre sur l'origine des esp\`{e}ces : 
\textit{The amount of food for each species of course gives the extreme
limit to which each can increase{\tiny \ }; but very frequently it is not
the obtaining food, but the serving as prey to other animals which
determines the average numbers of a species. Thus, there seems to be little
doubt that the stock of partridges, grouse and hares on any large estate
depends chiefly on the destruction of vermin. If not one head of game were
shot during the next twenty years in England, and, at the same time, if no
vermin were destroyed, there would, in all probability, be less game than at
present, although hundreds of thousands of game animals are now annually shot%
}.

\begin{center}
\includegraphics[scale=1]{Volterra1.png} %
\includegraphics[scale=1]{Volterra2.png}
\end{center}


\begin{center}
{\small Recueil de trac\'{e}s de solutions du mod\`{e}le de Lotka-Volterra
[4, pp. 35, 40, 47].}

\bigskip
\end{center}

\noindent Dans la suite de l'\OE uvre, Volterra sort l'artillerie lourde
quand il s'attaque \`{a} des associations biologiques impliquant un nombre
quelconque d'esp\`{e}ces, concourant pour la m\^{e}me nourriture ou se
servant de nourriture l'un pour l'autre. Mais l\`{a} aussi, il convient de
nuancer : tous les syst\`{e}mes consid\'{e}r\'{e}s sont quadratiques et \`{a}
partie lin\'{e}aire diagonale, si l'on exclut un cas isol\'{e} traitant des
fluctuations forc\'{e}es et relevant du cas non autonome. Cela provient de
la supposition que la probabilit\'{e} de rencontre entre deux individus
provenant d'esp\`{e}ces diff\'{e}rentes est toujours proportionnelle au
produit des effectifs des deux esp\`{e}ces. Simplement quadratiques ? Et
dire qu'une classification topologique compl\`{e}te des portraits de phase
globaux des syst\`{e}mes planaires et quadratiques fait encore d\'{e}faut,
celle-ci \'{e}tant toujours bloqu\'{e}e par la deuxi\`{e}me partie du $16$e
probl\`{e}me de Hilbert pour lequel tout ce que l'on sait \`{a} l'heure
actuelle dans le cas quadratique est que $H(2)\geq 4.$ Ensuite, la
distinction faite par Volterra entre un nombre $n$ pair et impair d'esp\`{e}%
ces est aussi originale qu'intrigante. Pour $n$ pair, le rapprochement
implicite entre de telles associations biologiques et les syst\`{e}mes
hamiltoniens en m\'{e}canique c\'{e}leste devient \'{e}vident pour le
lecteur, et ce \`{a} mesure que l'on \'{e}voque la commensurabilit\'{e} des p%
\'{e}riodes ou encore la superposition de $n/2$ (le nombre de degr\'{e}s de
libert\'{e}) fluctuations non amorties ayant chacune sa propre p\'{e}riode.
Notons tout de m\^{e}me que pour $n$ impair, la loi qui exclut toute
coexistence born\'{e}e entre esp\`{e}ces est \`{a} prendre avec pr\'{e}%
caution dans le cas g\'{e}n\'{e}ral puisque l'on sait, par exemple, qu'une
chaine alimentaire \`{a} trois niveaux pourrait tr\`{e}s bien se retrouver pi%
\'{e}g\'{e}e dans un attracteur \'{e}trange. Et justement, lorsque Volterra
entame l'exercice p\'{e}rilleux qui consiste \`{a} g\'{e}n\'{e}raliser ses
trois lois fondamentales aux associations biologiques impliquant un nombre
quelconque d'esp\`{e}ces, il se voit oblig\'{e} d'exclure la super-pr\'{e}%
dation du paysage pour se ramener au cas pair et obtenir par suite une
version g\'{e}n\'{e}rale, mais toujours nuanc\'{e}e, de la troisi\`{e}me
loi. On comprend finalement que Volterra se retrouvait bien dans l'analyse
des associations qui pourraient s'apparenter aux syst\`{e}mes hamiltoniens
int\'{e}grables au sens de Liouville, mais que la super-pr\'{e}dation -- ne
serait-ce qu'entre trois esp\`{e}ces -- \'{e}tait per\c{c}ue comme une 
\textit{perturbation} qui l'emp\^{e}chait de formuler des lois g\'{e}n\'{e}%
rales. On est m\^{e}me tent\'{e} de dire qu'il lui manquait une sorte d'\'{e}%
quivalent biologique de la th\'{e}orie KAM (on le sait, c'est pour
Kolmogorov, Arnold et Moser) pour pouvoir promulguer une loi universelle qui
r\'{e}girait toutes les formes de luttes pour la vie. \textit{Yes, we KAM!}

\section{\'{E}pilogue: Allons (re)voir Metropolis, le film !}

\noindent Notons que, math\'{e}matiquement, le mod\`{e}le de Lotka-Volterra
est l'un des repr\'{e}sentants \textquotedblleft
minimalistes\textquotedblright\ de la classe des syst\`{e}mes diff\'{e}%
rentiels non lin\'{e}aires, planaires, autonomes et coupl\'{e}s. Cela ne
veut pas dire pour autant que sa r\'{e}solution est triviale. Dans un sens,
l'\'{e}quation diff\'{e}rentielle propos\'{e}e par Joseph Liouville au XIXe
est beaucoup plus simple{\tiny \ }; elle est scalaire du premier ordre,
quoique non autonome, mais dont la r\'{e}solution ne se ram\`{e}ne pas \`{a}
des quadratures. Notons aussi, et ceci n'est nullement dans un but de
diminuer de quelque fa\c{c}on de son importance scientifique, que le mod\`{e}%
le proie-pr\'{e}dateur et l'analyse qui s'y rapporte ne constituent qu'une
infime partie de -- pour ne pas dire un d\'{e}tail presque insignifiant dans
-- l'\OE uvre magistrale d'Alfred Lotka. L'analyse c\'{e}r\'{e}brale que
l'auteur consacre par exemple \`{a} la notion de conscience, entre autres
notions, d\'{e}bat plus que d'actualit\'{e} avec l'essor de l'intelligence
artificielle et la r\'{e}volution quantique, est infiniment plus profonde
que les quelques manipulations alg\'{e}briques et techniques menant au trac%
\'{e} des ovo\"{\i}des. De m\^{e}me du c\^{o}t\'{e} de Vito Volterra, dont
la proposition et l'analyse de mod\`{e}les r\'{e}gissant l'interaction entre
esp\`{e}ces ne relevaient que d'un simple et heureux concours de
circonstances. Il devient donc clair que l'on ne devrait pas parler des \'{e}%
quations de Lotka-Volterra en dynamique des populations au m\^{e}me titre
que, par exemple, l'\'{e}quation de Schr\"{o}dinger en m\'{e}canique
quantique, \'{e}labor\'{e}e la m\^{e}me ann\'{e}e. Et il serait r\'{e}%
ducteur, voire insolent envers les auteurs, vu l'immensit\'{e} et la
profondeur de leur \OE uvre, de pr\'{e}senter le mod\`{e}le de
Lotka-Volterra comme une trouvaille d'esprit majeure, alors qu'une d\'{e}%
cennie auparavant, Albert Einstein bouleversait d\'{e}j\`{a} notre vision du
monde par sa th\'{e}orie de la relativit\'{e} g\'{e}n\'{e}rale. Ce serait
donc une caricature de d\'{e}battre de la paternit\'{e} du mod\`{e}le
proie-pr\'{e}dateur au m\^{e}me titre que la d\'{e}couverte, par exemple, du
calcul infinit\'{e}simal et du th\'{e}or\`{e}me fondamental de l'analyse. Et
dire que certains auteurs s'obstinent et utilisent sciemment la d\'{e}%
nomination Volterra-Lotka, par opposition au classique Lotka-Volterra, ne
lui enlevant n\'{e}anmoins en rien de sa belle euphonie ! On l'aura donc
compris, en termes plus simples, encore que le r\`{e}gne animal pourrait
protester contre cette simplification excessive de son comportement,
quiconque sachant ce que sont une d\'{e}riv\'{e}e et une pr\'{e}dation, muni
d'un minimum de bon sens, aurait exprim\'{e} math\'{e}matiquement le
quotidien des proies et des pr\'{e}dateurs \`{a} l'aide des deux fameuses 
\'{e}quations, et Lotka et Volterra n'en diraient pas le contraire.
D'ailleurs, ayant pris connaissance du travail men\'{e} \`{a} ce sujet
outre-Atlantique, Volterra s'est content\'{e} de le signaler dans une simple
note de bas de page, mais ce qu'il revendiquait \`{a} juste titre, c'est le
cadre g\'{e}n\'{e}ral des associations biologiques et les diff\'{e}rentes
lois qui les r\'{e}gissaient, dont l'\'{e}laboration faisait l'objet r\'{e}%
el de son travail, et qui d\'{e}passait g\'{e}n\'{e}reusement la r\'{e}ponse
qu'il devait \`{a} D'Ancona. On connait la suite, les Mod\`{e}les G\'{e}n%
\'{e}ralis\'{e}s de Lotka-Volterra et leur histoire centenaire !
Malheureusement, l'\OE uvre originelle de Lotka et de Volterra demeure en sa
grande partie m\'{e}connue du milieu universitaire, dans le sens o\`{u} l'on
retourne rarement aux sources, pr\'{e}f\'{e}rant se r\'{e}f\'{e}rer \`{a}
des articles interm\'{e}diaires, et le nom des deux auteurs, quand il est 
\'{e}voqu\'{e}, ne renvoie gu\`{e}re au-del\`{a} des deux petites \'{e}%
quations qui en sont devenues presque la signature.

\bigskip

\noindent Mais si le mod\`{e}le de Lotka-Volterra est d'une telle simplicit%
\'{e}, pourquoi fascine-t-il tant ? Justement, c'est la simplicit\'{e}
presque enfantine du couplage entre deux modes d'\'{e}volution math\'{e}%
matiquement triviaux, mais existentiellement antipodaux, \`{a} savoir l'\'{e}%
panouissement des proies en l'absence de pr\'{e}dateurs et l'extinction
douloureuse de ceux-ci faute de proies, et dont \'{e}merge cette magnifique 
\textit{horloge battante, }r\'{e}partissant \'{e}quitablement jouissance et
souffrance au sein des deux populations, c'est cette simplicit\'{e} donc,
qui fascine quiconque se voyant exemplifier un syst\`{e}me diff\'{e}rentiel
dans un cours de base traitant de la th\'{e}orie qualitative des \'{e}%
quations diff\'{e}rentielles. On connait la suite, lorsqu'on enchaine avec
le mod\`{e}le de van der Pol, puis, par un geste lib\'{e}rateur, sous le
regard impuissant du th\'{e}or\`{e}me de Poincar\'{e}-Bendixson, on saute du
plan pour plonger dans l'espace ambiant, en exhibant par exemple le mod\`{e}%
le de Lorenz, avec son attracteur, aussi \'{e}trange que familier !

\bigskip

\noindent \newpage \noindent Aujourd'hui, on ne traite pas n\'{e}%
cessairement le mod\`{e}le proie-pr\'{e}dateur (et ses variantes) comme
l'ont fait originellement Lotka et Volterra. Le vocabulaire a \'{e}volu\'{e}%
, les outils qualitatifs aussi. Et depuis que l'on s'est lib\'{e}r\'{e} de
l'id\'{e}e infructueuse d'une int\'{e}gration explicite de nos \'{e}quations
diff\'{e}rentielles, comme d'ailleurs nous avons appris \`{a} nous dresser
sur nos jambes et avons lib\'{e}r\'{e} nos mains, le reflexe primaire est de
lin\'{e}ariser au voisinage des deux \'{e}quilibres. Le th\'{e}or\`{e}me de
Hartman-Grobman, ce bijou de la th\'{e}orie qualitative des \'{e}quations
diff\'{e}rentielles, permet de conclure imm\'{e}diatement en la nature
topologique de l'\'{e}quilibre de l'extinction. On continue donc de parler
de point-selle (topologique) bien que celui-ci suppose la juxtaposition de
quatre secteurs hyperboliques. L'\'{e}quilibre de la coexistence se r\'{e}v%
\`{e}le, lui, non hyperbolique. C'est un centre pour le lin\'{e}aris\'{e}.
On sait, apr\`{e}s passage aux coordonn\'{e}es polaires et quelques
manipulations alg\'{e}briques, suivies d'un subtil usage du lemme d'Ascoli,
que l'ajout de termes non lin\'{e}aires, lorsqu'il ne pourrait pr\'{e}server
la nature topologique de l'\'{e}quilibre -- comme dans un cas trivial relev%
\'{e} par Poincar\'{e}, celui de la manifestation de certaines sym\'{e}tries
axiales, il pourrait tr\`{e}s bien le transformer en un foyer (attractif ou r%
\'{e}pulsif), ou encore, ce qui est fascinant, en un centre-foyer, lorsqu'un
nombre infini de cycles limites surgissent de nulle part et viennent
s'accumuler autour de l'\'{e}quilibre. Depuis maintenant plus d'un si\`{e}%
cle, on sait que ce dernier cas ne pourrait avoir lieu pour un champ
analytique, en particulier polynomial. Et c'est \`{a} ce moment pr\'{e}cis o%
\`{u} la constante du mouvement, vue comme fonction de Liapounov, vient
trancher la question d'une \'{e}ventuelle attraction ou r\'{e}pulsion, pour
exclure le caract\`{e}re spiral des trajectoires et confirmer d\'{e}%
finitivement leur cyclicit\'{e} au voisinage de l'\'{e}quilibre de la
coexistence. Bien entendu, la positivit\'{e} des solutions (la non
extinction), ne serait-ce th\'{e}oriquement que pour un nombre initial de
quelques proies et pr\'{e}dateurs, invit\'{e}s \`{a} ouvrir le bal de la
lutte pour la vie, la bornitude de celles-ci, ainsi que leur caract\`{e}re
global, sont des questions sous-jacentes que l'on ne pourrait ignorer si
l'on veut cr\'{e}er un arc narratif assez complet autour du mod\`{e}le de
Lotka-Volterra\footnote{\textit{Nous dirigeons l'attention du lecteur vers
(et invitons \`{a} modifier) la page Wikip\'{e}dia du mod\`{e}le de
Lotka-Volterra\ o\`{u}, apr\`{e}s lin\'{e}arisation au voisinage de l'\'{e}%
quilibre de la coexistence et mise en \'{e}vidence des deux valeurs propres
imaginaires pures, on conclut en la nature de celui-ci sans justification.
La version en anglais est plus pr\'{e}cise, mais ne rend pas compte de l'%
\'{e}ventualit\'{e} d'un centre-foyer.}}.

\bigskip

\noindent P\'{e}dagogiquement, il semble donc que le darwinisme des petites p%
\'{e}pites scientifiques a propuls\'{e} le mod\`{e}le de Lotka-Volterra en
dynamique des populations au podium des mod\`{e}les les plus enseign\'{e}s 
\`{a} l'universit\'{e}, tout comme le mod\`{e}le de van der Pol en th\'{e}%
orie des circuits, et ce pour le contraste saisissant entre la simplicit\'{e}
des \'{e}quations, la richesse des outils qualitatifs mis en \oe uvre pour
leur \'{e}tude -- le mod\`{e}le en soi ne serait gu\`{e}re qu'un pr\'{e}%
texte pour tester la maitrise de tels outils, ainsi que les le\c{c}ons qui
en d\'{e}coulent et dont l'interpr\'{e}tation renvoie \`{a} des applications
bien au-del\`{a} de leur champ disciplinaire traditionnel. Po\'{e}tiquement,
dans notre imaginaire collectif, en \'{e}voquant la trag\'{e}die \'{e}%
ternelle de la lutte pour la vie, tout devrait rappeler les protagonistes du
mod\`{e}le de Lotka-Volterra, la proie et le pr\'{e}dateur, \^{e}tres
intemporels et mythiques. \textit{Ils n'\'{e}galent pas en gr\^{a}ce et en po%
\'{e}sie le plus lourd \'{e}gipan, le faune le plus \'{e}pais de Sicile ou
de Thessalie. Mais ce sont des demi-dieux encore}, dirait Anatole France, le
grand homme de lettres auquel Lotka fait r\'{e}f\'{e}rence \`{a} trois
reprises dans son \OE uvre, et dont l'auteur de cette note n'avait pas manqu%
\'{e} de comm\'{e}morer le centenaire de la mort, en publiant une sorte de
fiction math\'{e}matico-litt\'{e}raire, sur cette m\^{e}me plateforme%
\footnote{%
F. Zinoun, \textit{Bourbaki, ou comment Anatole France a r\'{e}invent\'{e}
la quantification existentielle}, arXiv:2410.09553 [math.HO] (2024).}.

\bigskip

\noindent Enfin, Metropolis, le roman de Thea von Harbou (1926), puis
l'adaptation de Fritz Lang (1927), ce chef-d'\oe uvre du cin\'{e}ma muet et
de la science-fiction expressionniste, ou plut\^{o}t n\'{e}o-objective,
allemande. Nous l'avons d\'{e}j\`{a} dit, il ne s'agissait pas ici d'\'{e}%
tablir un quelconque lien (et encore moins, de math\'{e}matiser quoi que ce
soit), entre le mod\`{e}le pr\'{e}dateur-proie et le mod\`{e}le soci\'{e}tal
dystopique des m\'{e}tropolitains. Pourtant, nous autres math\'{e}maticiens,
pourrions pr\'{e}tentieusement exprimer en \'{e}quations l'interaction
entre, d'une part, la force de travail ouvri\`{e}re de la ville basse (les
mains), \'{e}voluant selon un mod\`{e}le logistique et produisant les
richesses de la cit\'{e}, tout en subissant l'usure physique et l'ali\'{e}%
nation mentale, et d'autre part, l'accumulation du capital et le luxe qui
s'en apparente par l'\'{e}lite (le cerveau), avec tout ce qui s'impose comme
co\^{u}t pour la conception de la ville et son entretien. La m\'{e}diation
(le c\oe ur) serait une sorte de fonction de contr\^{o}le, r\'{e}gulant les
ressentiments de la classe ouvri\`{e}re envers l'\'{e}lite ainsi que la peur
bourgeoise de \textit{la pr\'{e}dation ouvri\`{e}re}, reprenant ici un
concept de Michel Foucault, le philosophe centenaire. Elle semble porter un
message d'espoir et de confiance, pr\'{e}venant contre une insurrection
sociale et invoquant \textit{la bonne intention} de part et d'autre de la
ville: \textit{il n'y a pas l\`{a} de quoi d\'{e}truire Metropolis}, aurait
dit Voltaire ! Agissant donc comme fonction d'utilit\'{e} partag\'{e}e,
certains n'h\'{e}siteront pas \`{a} faire appel \`{a} la th\'{e}orie des jeux%
{\tiny \ }; d'autres, surexcit\'{e}s, verront en le point de rupture d\'{e}%
clench\'{e} par le robot humano\"{\i}de le pr\'{e}texte id\'{e}al pour \'{e}%
voquer la th\'{e}orie des catastrophes de Ren\'{e} Thom ! Pourtant, on le
sait, un mod\`{e}le math\'{e}matique -- aussi \'{e}labor\'{e} soit-il -- ne
saurait capturer la dimension symbolique, esth\'{e}tique et humaine de l'\OE %
uvre. Et c'est justement cette dimension humaine, transcendant tout syst\`{e}%
me d'\'{e}quations et \'{e}chappant fort heureusement \`{a} l'imp\'{e}%
rialisme des math\'{e}maticiens et leur redoutable arme de mod\'{e}lisation
massive, qui nous renvoie \`{a} notre \textit{humanitude}, reprenant un
terme cher \`{a} Albert Jacquard, dans son \textit{H\'{e}ritage de la libert%
\'{e}}. Telle un Cercle Rouge, c'est elle qui nous a r\'{e}unis, un si\`{e}%
cle apr\`{e}s leur cr\'{e}ation, autour de l'\OE uvre scientifique, de l'\OE %
uvre litt\'{e}raire ainsi que l'\OE uvre cin\'{e}matographique, nous amenant 
\`{a} faire des analogies aussi savoureuses que d\'{e}routantes. Sacr\'{e}
mot de l'ann\'{e}e par le Cambridge Dictionary, \textit{human}, il le sera
peut-\^{e}tre pour tout le mill\'{e}naire. Et pour le neuvi\`{e}me
centenaire d'Averro\`{e}s, nous continuons de fantasmer pour nous affirmer
en tant qu'humains. C'est notre meilleur alibi, et c'est fort bien ainsi !

\bigskip

\bigskip



\newpage \bigskip \bigskip \bigskip \bigskip \vspace*{1cm}

\begin{center}
*****

\bigskip
\end{center}

\textit{Alors que j'\'{e}tais en train de finaliser (une premi\`{e}re
version de) la pr\'{e}sente note et m'appr\^{e}tais \`{a} la d\'{e}poser sur
arXiv, la nouvelle est tomb\'{e}e : l'hypoth\`{e}se de Riemann serait d\'{e}%
montr\'{e}e \`{a} l'aide de Claude, le mod\`{e}le d'Anthropic, laquelle d%
\'{e}monstration -- aux 17 millions de lignes de code Lean -- serait
informatiquement valid\'{e}e lors d'une d\'{e}claration conjointe de la Lean
FRO et la Mathlib Initiative. R\'{e}cap : alors que le Saint Graal de la th%
\'{e}orie des nombres semble d\'{e}sormais \`{a} port\'{e}e de main de la
communaut\'{e}, et en attendant le }$P\ vs\ NP,$\textit{\ dont la r\'{e}%
solution ne serait qu'une question de temps (polynomial !), un membre de
cette m\^{e}me communaut\'{e} s'enivrait \`{a} comm\'{e}morer le centenaire
de quelques petites \'{e}quations, d'un roman, et d'un film muet. Un peu
perplexe, apr\`{e}s avoir visionn\'{e} quelques-unes des innombrables vid%
\'{e}os relatant le sujet et qui commen\c{c}aient \`{a} inonder le web, je
me suis content\'{e} de faire ce petit commentaire, \`{a} prendre au second
degr\'{e}, \'{e}voquant une partie des paroles de \textquotedblleft
Manchester, England\textquotedblright , et chant\'{e}es par George Berger
(Treat Williams) dans l'adaptation cin\'{e}matographique Hair (1979), alors
qu'il d\'{e}filait pour embarquer dans le Lockheed C-130 Hercules, partant
vers l'inconnu : }

\bigskip

\textit{(...)}

\textit{And I'm a genius genius}

\textit{I believe in God}

\textit{And I believe that God}

\textit{Believes in Claude}

\textit{(...) }

\bigskip

\begin{flushright}
--- \textit{F. Zinoun}

\vspace{0.2cm}

\textit{Rabat, automne 2026}
\end{flushright}

\textit{\bigskip }

\end{document}